\documentclass[a4paper,
]{amsart}

\usepackage{todonotes}
\usepackage{enumitem}
\usepackage{array}
\usepackage{amssymb}
\usepackage{mathtools}
\usepackage{microtype}
\usepackage{faktor}
\usepackage{tikz}
\usetikzlibrary{arrows}
\usetikzlibrary{decorations.pathmorphing}
\tikzset{snake it/.style={decorate, decoration=snake}}
\usepackage{tikz-cd}

\usepackage{thmtools}
\usepackage{tcolorbox}
\tcbuselibrary{breakable}
\usepackage{hyperref}
\hypersetup{urlcolor=blue, citecolor=blue, linkcolor=blue, colorlinks=true}
\usepackage[capitalise,nameinlink]{cleveref}
\usepackage{csquotes}
\usepackage[english]{babel}

\newcolumntype{L}{>{\scriptstyle}l}
\newcolumntype{C}{>{\scriptstyle}c}
\newcolumntype{R}{>{\scriptstyle}r}

\definecolor{grau1}{RGB}{100, 100, 100}
\definecolor{grau2}{RGB}{150, 150, 150}
\definecolor{grau3}{RGB}{200, 200, 200}

\DeclareMathAlphabet{\mathpzc}{OT1}{pzc}{m}{it}

\usepackage[style=alphabetic,backend=bibtex,maxnames=5,maxalphanames=5,doi=true,isbn=false,url=false]{biblatex}
\bibliography{literature.bib}

\renewbibmacro{in:}{}
\renewbibmacro*{issue+date}{%
\ifboolexpr{not test {\iffieldundef{year}} or not test {\iffieldundef{issue}}}
{\printtext[parens]{%
\iffieldundef{issue}
{\usebibmacro{date}}
{\printfield{issue}%
\setunit*{\addspace}%
\usebibmacro{date}}}}
{}%
\newunit}

\let\oldtocsection=\tocsection
\let\oldtocsubsection=\tocsubsection
\let\oldtocsubsubsection=\tocsubsubsection
\renewcommand{\tocsection}[2]{\hspace{0em}\oldtocsection{#1}{#2}}
\renewcommand{\tocsubsection}[2]{\hspace{1em}\oldtocsubsection{#1}{#2}}
\renewcommand{\tocsubsubsection}[2]{\hspace{2em}\oldtocsubsubsection{#1}{#2}}

\theoremstyle{plain}
\newtheorem{bigthm}{Theorem}

\newtheorem{bigcor}[bigthm]{Corollary}

\newtheorem{theorem}{Theorem}[section]
\newtheorem{lemma}[theorem]{Lemma}
\newtheorem{prop}[theorem]{Proposition}
\newtheorem{cor}[theorem]{Corollary}

\newtheorem{problem}[theorem]{Problem}

\newtheorem{claim}{Claim}
\newtheorem*{claim*}{Claim}

\theoremstyle{definition}

\newtheorem*{definition}{Definition}

\theoremstyle{remark}

\newtheorem{remark}[theorem]{Remark}

\newcommand{\nocontentsline}[3]{}
\newcommand{\tocless}[2]{\bgroup\let\addcontentsline=\nocontentsline#1{#2}\egroup}
\newcommand{\dref}[1]{\hyperref[#1]{Diagram \ref*{#1}}}

\setenumerate[1]{leftmargin=*,labelindent=0pt,label=(\roman*),}

\newcommand{\pref}[2]{\hyperref[#1]{#2 \ref*{#1}}}
\newcommand{\id}{\ensuremath{\operatorname{id}}}
\newcommand{\im}{\ensuremath{\operatorname{im}}}
\newcommand{\Spin}{{\ensuremath{\operatorname{Spin}}}}

\newcommand{\scal}{\ensuremath{\operatorname{scal}}}

\newcommand{\too}{\longrightarrow}

\newcommand{\res}{\mathrm{res}}
\newcommand{\pr}{\mathrm{pr}}

\newcommand{\simarrow}{\overset{\simeq}\longrightarrow}
\newcommand{\embeds}{\hookrightarrow}
\newcommand{\actson}{\curvearrowright}

\DeclareMathOperator{\inddiff}{\mathrm{inddiff}}

\newcommand{\eps}{\varepsilon}

\newcommand{\calR}{\mathcal{R}}

\newcommand{\calC}{\mathcal{C}}

\newcommand{\calX}{\mathcal{X}}

\newcommand{\bbZ}{\mathbb{Z}}

\newcommand{\bbR}{\mathbb{R}}

\newcommand{\ahat}{\hat{\mathcal{A}}}

\newcommand{\cp}[1]{\mathbb{CP}^{#1}}

\newcommand{\op}{{\mathrm{op}}}

\newcommand{\ko}{{\mathrm{KO}}}
\newcommand{\pt}{{\mathrm{pt}}}

\newcommand{\product}{\mathrm{prod}}

\newcommand{\two}{\mathrm{I\!I}}
\newcommand{\yamabe}{\mathrm{Y}}

\newcommand{\dr}{\mathrm{dr}}
\newcommand{\tor}{\mathrm{tor}}
\newcommand{\psc}{{+}}

\newcommand{\meancurv}{\mathrm{H}}

\begin{document}

\author[Georg Frenck]{Georg Frenck}
\email{\href{mailto:georg.frenck@math.uni-augsburg.de}{georg.frenck@math.uni-augsburg.de}}
\email{\href{mailto:math@frenck.net}{math@frenck.net}}
\urladdr{\href{http://frenck.net/Math}{Frenck.net/Math}}
\address{Universität Augsburg, Universitätsstr.~14, 86159 Augsburg, Germany}

\author[Demetre Kazaras]{Demetre Kazaras}
\email{\href{mailto:kazarasd@msu.edu}{kazarasd@msu.edu}}
\urladdr{\href{https://sites.google.com/view/dkazaras-homepage}{sites.google.com/view/dkazaras-homepage}}
\address{Michigan State University, East Lansing, MI, USA 48824}

\subjclass[2010]{}
\keywords{}

\title[PSC metrics with Yamabe positive boundary]{The Space of psc metrics with Yamabe positive boundary}

\begin{abstract} 
  Given a compact manifold $W$ with boundary, we show that the space of psc metrics that are of product form near the boundary is weakly equivalent to the space of psc metrics with minimal, Yamabe positive boundary.
  As an application, we give an alternative proof of the fact that the space of psc metrics with mean convex boundary on the $3$-disk is contractible.
\end{abstract}

\maketitle

\tableofcontents

\section{Introduction}\label{sec:introduction}

On a given compact manifold $W$ of dimension at least $2$ with nonempty boundary, the space of positive scalar curvature (psc) metrics is contractible by virtue of Gromov's $h$-principle.
This contractibility fails in general once one imposes geometric boundary conditions, such as minimal or product boundary.
In their recent work \cite{Carlotto-Li_Constrained-deformations-of-positive-scalar-curvature-metrics-II}, Carlotto and Li show that the space of positive scalar curvature metrics with minimal boundary on a compact $3$-manifold is either empty or weakly contractible.
Their proof is based on a detailed analysis of the Ricci-flow techniques developed by Bamler--Kleiner in \cite{Bamler-Kleiner_Ricci-flow-and-contractibility-of-spaces-of-metrics}.

\medskip

A motivating application of the present article is to give a new and conceptually different proof of this result under the additional hypothesis that every boundary component is spherical.
In fact, our main theorem implies that the space of psc metrics with minimal, spherical boundary on a $3$-manifold is actually weakly equivalent to the space of psc metrics with product boundary.
For the latter space, restriction to the boundary is a fibration and a chase through the long exact sequence of homotopy groups combined with the weak contractibility results from \cite{Bamler-Kleiner_Ricci-flow-and-contractibility-of-spaces-of-metrics} and \cite{Rosenberg-Stolz_Metrics-of-positive-scalar-curvature-and-connections-with-surgery} allows us to deduce weak contractibility.

\medskip

To state our result, let $W$ be a manifold with boundary $\partial W$ and let $i\colon \partial W\embeds W$ be the inclusion.
We define the following spaces of Riemannian metrics:
\begin{align*}
  \calR^{\psc}_{\product}(W)&\coloneq\{g\text{ psc metric on $W$ with } g=g_\partial+\dr^2 \text{ near }\partial W\}\\
  \calR^{\psc}_{\meancurv=0, \yamabe_\partial>0}(W)&\coloneq\{g\text{ psc metric on W with } \meancurv_g=0 \text{, } g_\partial = i^*g \text{ is Yamabe positive}\}.
\end{align*}
Our main result is the following:
\begin{bigthm}\label{thm:main}
  For every compact manifold with boundary, the inclusion 
  \[
  \begin{tikzcd}
    \calR^{\psc}_{\product}(W) \arrow[r,hook]  &\calR^{\psc}_{\meancurv=0, \yamabe_\partial>0}(W)
  \end{tikzcd}
  \]
  is a weak homotopy equivalence.
\end{bigthm}

Akutagawa and Botvinnik have shown in \cite{Akutagawa-Botvinnik_Manifolds-of-positive-scalar-curvature-and-conformal-cobordism-theory} showed that the space $\calR^{\psc}_{\product}(W)$ is nonempty if and only if the space $\calR^{\psc}_{\meancurv=0, \yamabe_\partial>0}(W)$ is nonempty.
\cref{thm:main} can be seen as a parametrized refinement of their result.

\medskip

The Yamabe-positivity assumption on the boundary is essential.
As observed in \cite[Remark~4.10]{Bar-Hanke_Boundary-conditions-for-scalar-curvature}, there are manifolds $W$ (for example if $W = T^{n-2}\times D^2$) admitting positive scalar curvature metrics with minimal boundary although $\partial W$ admits no positive scalar curvature metric.
For such manifolds,
\[ \mathcal R^{\psc}_{\mathrm{prod}}(W)=\varnothing, \qquad \mathcal R^{\psc}_{H=0}(W)\neq\varnothing. \]
Even when $\partial W$ itself admits positive scalar curvature, the Yamabe-positive subspace can fail to capture the homotopy type of the full space of metrics with minimal boundary; see \cref{main:cor-k3} below.

\medskip

The particular choice of the minimal-boundary condition is not restrictive.
By \cite[Corollary 4.3]{Bar-Hanke_Boundary-conditions-for-scalar-curvature}, the homotopy type of the space $\calR^{\psc}_{\meancurv=0,\yamabe_\partial>0}(W)$ does not change if one replaces the boundary condition $\meancurv=0$ by totally geodesic, mean convex or strictly mean convex boundary ($\two=0$, $\rm H\geq 0$ or $\rm H>0$), or if one instead considers the space $\calR^{\psc}_{\rm D, \yamabe_\partial>0}(W)$ of psc metrics which have Yamabe positive boundary and are doubling, that is, their double induces a smooth psc metric on the double of $W$.
In our proofs we will work with the space $\calR^{\psc}_{\two=0,\yamabe_\partial>0}(W)$ instead of $\calR^{\psc}_{\meancurv=0,\yamabe_\partial>0}(W)$, but we will stick to $\calR^{\psc}_{\meancurv=0,\yamabe_\partial>0}(W)$ for the presentation of our main results.

\medskip

\cref{thm:main} also compares Yamabe positivity of the boundary with pointwise positive scalar curvature of the induced boundary metric.
Let
\[\calR^{\psc}_{\meancurv=0,\scal_\partial>0}(W)\subset \calR^{\psc}_{\meancurv=0,\yamabe_\partial>0}(W)\]
denote the subspace where the induced metric on the boundary has positive scalar curvature.
Combining \cref{thm:main} with \cite[Corollary 4.9]{Bar-Hanke_Boundary-conditions-for-scalar-curvature} implies that the inclusion 
\[\begin{tikzcd}
  \calR^{\psc}_{\meancurv=0,\scal_\partial>0}(W) \arrow[r,hook]  &\calR^{\psc}_{\meancurv=0, \yamabe_\partial>0}(W)
\end{tikzcd}\]
is a weak homotopy equivalence.
For instance, any psc metric on $W$ with stably minimal boundary can be deformed through psc metrics with minimal, Yamabe positive boundary to one which induces a psc metric on the boundary.

\subsection*{Applications}
The first application of \cref{thm:main} is the result of Carlotto and Li mentioned above.

\begin{bigcor}\label{main:cor-3-disk}
  Let $W$ be an orientable $3$-manifold whose boundary is a disjoint union of spheres.
  Then, the space $\calR^{\psc}_{\meancurv=0}(W)$ of psc metrics on $W$ with minimal boundary is either empty or weakly contractible.
  In particular, $\calR_{\meancurv=0}^{\psc}(D^3)\simeq\ast$.
\end{bigcor}

Together with \cite[Corollary 4.3]{Bar-Hanke_Boundary-conditions-for-scalar-curvature} this recovers the main result of \cite{Carlotto-Li_Constrained-deformations-of-positive-scalar-curvature-metrics-II} for $3$-manifolds with spherical boundary.
Because there is no dimensional restriction in \cref{thm:main}, we also obtain results in higher dimensions.

\begin{bigcor}\label{main:cor-4d}
  For any closed $4$-manifold $M$ and any open coordinate ball $B\subset M$, there is a weak homotopy equivalence $\calR^{\psc}_{\meancurv=0, Y_\partial>0}(M\setminus B) \simeq \calR^{\psc}(M)$.
  In particular 
  \[\calR^{\psc}_{\meancurv=0, Y_\partial>0}(D^4) \simeq \calR^{\psc}(S^4),\]
  and if $M$ is simply connected and admits a metric of positive scalar curvature, then the space
  \[\calR^{\psc}_{\meancurv=0, Y_\partial>0}\Bigl(\underbrace{(S^2\times S^2)\#\dots\#(S^2\times S^2)}_{\ell\text{-times}}\# M \setminus B\Bigr)\]
  is not path-connected for infinitely many $\ell>0$.
\end{bigcor}

We remark that the above weak equivalence
\begin{align*}
  \calR^{\psc}_{\meancurv=0,\yamabe_\partial>0}(D^4)&\simarrow \calR^{\psc}(S^4) 
\end{align*}
is not given by doubling the psc metric on the disk, but rather by perturbing the metric to be round at the boundary and then gluing in a hemisphere- or torpedo-metric.
In fact, doubling fails to be weak equivalence in dimensions $n\ge7$ with $n\equiv0,1,3,7(8)$ for any compact spin manifold $W$ with nonempty boundary.
More precisely, upon replacing $\calR^{\psc}_{\meancurv=0}(W)$ with the weakly equivalent subspace $\calR^{\psc}_{\rm D}(W)\subset \calR^{\psc}_{\meancurv=0}(W)$ of doubling metrics, the composition
\[\pi_0(\calR^{\psc}_{\product}(W))\too\pi_0(\calR^{\psc}_{\rm D}(W))\too \pi_0(\calR^{\psc}(W^\op\cup W))\xrightarrow{\rm inddiff_g}\mathrm{KO}^{-n-1}(\ast)\]
is trivial for any reflection invariant metric $g$:
Ammann-Dahl-Humbert \cite[Section 2.2]{AmmannDahlHumbert} show that any reflection-invariant metric has invertible Dirac operator and hence ${\rm{inddiff}}_{g}(h\cup h^{op})=0$ for any doubled metric $h\cup h^{op}$.
We also provide a geometric proof of this vanishing for $W=D^n$ in \cref{prop:doublediff}.
However, by \cite[Theorem A]{berw}, the index difference map
\[\inddiff_{g}\colon\calR^+(W^\op\cup W)\to\mathrm{KO}^{-n-1}(\ast)\]
is surjective in dimensions $n\ge7$ with $n\equiv0,1,3,7(8)$ for any compact spin manifold $W$ with boundary.

\medskip

There are further results concerning the nontriviality of homotopy groups of $\calR^{\psc}_{\meancurv=0,\yamabe_\partial>0}(M)$, see \cref{thm:non-trivial-homotopy-groups}.
Our final application shows that the Yamabe condition on the boundary metric in \cref{thm:main} is essential, even when the boundary manifold admits positive scalar curvature.

\begin{bigcor}\label{main:cor-k3}
  Let $K$ be a $\rm K3$-surface and $B\subset K$ an open coordinate ball.
  Then, 
  \[\calR^{\psc}_{\meancurv=0, \yamabe_\partial>0}(K\setminus B)=\emptyset\not=\calR^{\psc}_{\meancurv=0}(K\setminus B).\]
  In particular, the spaces $\calR^{\psc}_{\meancurv=0,\yamabe_\partial>0}(W)$ and $\calR^{\psc}_{\meancurv=0}(W)$
  are generally not homotopy equivalent, even if $\partial W$ admits a psc metric.
\end{bigcor}

\subsection*{Outline of the proof of \texorpdfstring{\cref{thm:main}}{Theorem A}}
If $\dim(W)=2$, then \cref{thm:main} is vacuously correct, so we may assume $\dim(W)\ge3$.
By treating components separately, we may further assume that $W$ is connected.
We show that the inclusion $\calR^{\psc}_{\product}(W)\embeds \calR^{\psc}_{\two=0,\yamabe_\partial>0}(W)$ can be decomposed into a zig-zag of four weak homotopy equivalences.
To this end, recall that a metric $g$ on a manifold $W$ is called \emph{Yamabe positive}, if there is a conformal metric of positive scalar curvature and minimal boundary.
We consider the following spaces of Riemannian metrics on $W$: 
\begin{align*}
  \calR^{\psc}(W)&\coloneqq \{g \text{ Riemannian metric on } W\text{ with }\scal(g)>0\}\\
  \calR^{\yamabe>0}(W)&\coloneqq \{g \text{ Yamabe positive Riemannian metric on } W\}.
\end{align*}
and the following commutative diagram consisting of subspaces of $\calR^{\psc}(W)$ and $\calR^{\yamabe>0}(W)$ defined by various boundary conditions.
\renewcommand{\figurename}{Diagram}
\begin{figure}[ht]
  \begin{tikzpicture}
    \node (0) at (0,8){$\calR^{\psc}_{\product}(W)$};
    \node (1) at (0,6){$\calR^{\yamabe>0}_{\scal_\partial>0,\product}(W)$};
    \node (3) at (0,4){$\calR^{\yamabe>0}_{\two=0,\scal_\partial>0}(W)$};
    \node (4) at (0,2){$\calR^{\yamabe>0}_{\two=0,\yamabe_\partial>0}(W)$};
    \node (5) at (0,0){$\calR^{\psc}_{\two=0,\yamabe_\partial>0}(W)$};
    
    \node[anchor=west] at (1.3,8){$\coloneqq\ \{g\in\calR^{\psc}(W)\colon \ g = g_\partial+\dr^2\text{ near }\partial W\}$};
    \node[anchor=west] at (1.3,6){$\coloneqq\ \{g\in\calR^{\yamabe>0}(W)\colon \scal({g_\partial})>0,\ g = g_\partial+\dr^2\text{ near }\partial W\}$};
    \node[anchor=west] at (1.3,4){$\coloneqq\ \{g\in\calR^{\yamabe>0}(W)\colon \scal(g_\partial)>0,\ \two_g|_{\partial W}=0\}$};
    \node[anchor=west] at (1.3,2){$\coloneqq\  \{g\in\calR^{\yamabe>0}(W)\colon g_\partial \text{ is Yamabe positive},\ \two_g|_{\partial W}=0\}$};
    \node[anchor=west] at (1.3,0){$\coloneqq\  \{g\in\calR^{\psc}(W)\colon g_\partial \text{ is Yamabe positive},\ \two_g|_{\partial W}=0\}$};
    
    \draw[left hook->] (0) to node[left]{(1)} node[auto]{$\simeq$ \qquad(\cref{thm:(1)eq})} (1);
    \draw[left hook->] (1) to node[left]{(2)} node[auto]{$\simeq$ \qquad(\cref{lem:straightening})} (3);
    \draw[left hook->] (3) to node[left]{(3)} node[auto]{$\simeq$ \qquad(\cref{lem:make-boundary-curvature-positive})} (4);
    \draw[right hook->] (5) to node[left]{(4)} node[right]{$\simeq$ \qquad(\cref{lem:make-interior-curvature-positive})} (4);
    
    \draw[->] (0) -- (-2,8) --  node[rotate=180,above,sloped]{Inclusion from \cref{thm:main}} (-2,0) -- (5);
  \end{tikzpicture}
  \caption{The decomposition of the inclusion from \cref{thm:main} into a zig-zag of inclusions which are all weak homotopy equivalences.}\label{diag:roadmap}
\end{figure}
\renewcommand{\figurename}{Figure}
We show that the inclusions (1), (2), (3) and (4) are weak homotopy equivalences, which proves \cref{thm:main}.
For (1) and (2) we define relative deformations of compact families of metrics from the bigger space into the smaller one.
Concerning (1), the deformation is performed by constructing an appropriate family of conformal factors on the prolongation of $W$, which will preserve the product structure in a neighbourhood of the boundary.
This is done in \cref{sec:conformalchange}.
In the succeeding \cref{sec:straightening} we prove that (2) is a weak equivalence by a straightening procedure near the boundary which resembles the Kobayashi approximation theorem \cite[Lemma 3.2]{Kobayashi_Scalar-curvature-of-a-metric-with-unit-volume} (see also \cite[Proposition 4.6]{Akutagawa-Botvinnik_The-relative-Yamabe-invariant}).
Finally, (3) and (4) have similar proofs, which we give in \cref{sec:from-psc-to-conformal-psc}.
Here, we rely on the fact that the space of psc metrics in a given conformal class is convex, which was observed in \cite[Lemma 7.3]{Akutagawa-Botvinnik_The-relative-Yamabe-invariant}.
For convenience of the reader, we provide a proof of this fact in the appendix, see \cref{lem:convexity-of-positive-conformal-factors}.

\medskip

Let us close this introduction with a discussion of some open problems.
\subsection*{Is the boundary restriction a fibration?}

It is known that the restriction map 
\[\res\colon\calR^+_{\product}(M)\too\calR^+(\partial M)\]
is a fibration, see \cite[Theorem 1.1]{Ebert-Frenck_The-GromovLawsonChernysh-surgery-theorem}.
This gives a long exact sequence of homotopy groups and is the basis for the proof of odd-dimensional detection results of Botvinnik--Ebert--Randal-Williams.
Since we have a commutative square
\[\begin{tikzcd}
    \calR^+_\product(M) \arrow[rr] \arrow[d] 
      && \calR^+(\partial M) \arrow[d] \\
    \calR^+_{\two=0,\yamabe_\partial>0}(M) \arrow[rr]
      && \calR^{\yamabe>0}(\partial M)
\end{tikzcd}\]
where the vertical maps both are weak equivalences, we get a corresponding long exact sequence of homotopy groups for the lower map again.
Its fiber is the space of psc metrics on $M$ with minimal boundary and a prescribed, Yamabe positive metric on the boundary.
However, it is unclear, if the lower map is actually a fibration, meaning it is unclear if the homotopy groups of this space appear in the long exact sequence of the lower horizontal map.
Therefore, the following question is natural to ask:

\begin{problem}
    Is the map $\res\colon\calR^+_{\two=0,\yamabe_\partial>0}(M)\too \calR^{\yamabe>0}(\partial M)$ a fibration?
\end{problem}

\subsection*{What happens without $\yamabe_\partial >0$?}
If one drops the condition that the boundary restriction is Yamabe positive, that is considering the space $\calR^+_{\two=0}(M)$ instead of $\calR^+_{\two=0,\yamabe_\partial>0}(M)$, then the inclusion 
\[\calR^+_\product(M)\embeds\calR^+_{\two=0}(M)\]
is no longer a weak equivalence, as the product structure near the boundary forces the induced metric on the boundary to be positive.
For example, if $M=T^n\times D^2$, then the left-hand side is empty, while the right-hand side is not.
However, it is in general not known, if the spaces become homotopy equivalent if the boundary admits a psc metric.
In low-dimensional cases, this is still known to be false, see \cref{main:cor-k3}, however, this is observation is still based on existence of psc metrics.

It would be desirable to have an example where both spaces are non-empty but not homotopy equivalent.
For example it is known from \cite[Theorem A]{Frenck_Spaces-of-positive-scalar-curvature-metrics-on-totally-nonspin-manifolds-with-spin-boundary} that the space $\calR^+_{\two=0,\yamabe>0}({\cp{2n}\setminus D^{4n}})$ has infinitely many components if $n\ge2$.
One can investigate if these components collapse in $\calR^+_{\two=0}(\cp{2n}\setminus D^{4n})$.
That is, given two psc metrics $g_0,g_1$ on $\cp{2n}\setminus D^{4n}$ with minimal/totally geodesic/mean convex boundary (all of these are equivalent), is there a path $g_t$ of such psc metrics connecting $g_0$, $g_1$.
Thus, we ask the following.

\begin{problem}
    Is the space $\calR_{\two=0}^+(\cp{2n}\setminus D^{4n})$ path-connected for some $n\ge2$?
\end{problem}

\subsection*{What about replacing $\yamabe_\partial>0$ with $-\gamma\Delta_{g_{\partial}}+\scal>0$?}
Consider the space $\calR^\gamma(M)$ consisting of metrics $g$ on a closed manifold $M$ for which the generalized conformal Laplace operator $\Delta_\gamma\coloneqq -\gamma\Delta_g+\scal_g$ is positive.
By \cite[Theorem A]{Antonelli-Frenck-Hanke_spaces-of-metrics-with-positive-spectral-scalar-curvature}, the space $\calR^{\yamabe>0}(M)$ is equivalent to to $\calR^{\gamma}(M)$ if $\gamma\le c_n$, while $\calR^{\gamma}(M)$ is contractible if $\gamma>c_n$.
Thus, if $\calR^+_{\two=0, \Delta_\gamma>0}(W)$ denotes the space of psc metrics on $W$ for which the boundary metric lies in $\calR^\gamma(\partial W)$, it appears likely that the inclusions
\(
\calR^+_{\product}(M)\embeds\calR^+_{\two=0, \Delta_\gamma>0}(M)\embeds \calR^+_{\two=0,\yamabe>0}(M)
\)
are weak equivalences for $\gamma\le c_{n-1}$.
However, the obvious adjustment of \cref{lem:make-boundary-curvature-positive} does not yield a proof, as positivity of the operator $-\gamma\Delta_g+\scal_g$ is not invariant under conformal changes of the metric $g$.

\begin{problem}
    Are the inclusions
    \(
    \calR^+_{\product}(M)\embeds\calR^+_{\two=0, \Delta_\gamma>0}(M)\embeds \calR^+_{\two=0,\yamabe>0}(M)
    \)
    weak homotopy equivalences?
\end{problem}

\subsection*{Acknowledgements}
We would like to thank Kazuo Akutagawa and Boris Botvinnik for discussions regarding their papers \cite{Akutagawa-Botvinnik_Manifolds-of-positive-scalar-curvature-and-conformal-cobordism-theory,Akutagawa-Botvinnik_The-relative-Yamabe-invariant}.
This work was initiated during D.K.'s visit to the Institute of Mathematics at University of Augsburg in 2024, which he thanks their hospitality.
G.F. was supported by the SPP-2026 \emph{Geometry at infinity}, by the CRC~1785 \emph{Generalised Motivic Methods in Geometry} and by the University of Göttingen.

\subsection*{AI-disclosure}
This manuscript was originally prepared without the use of AI.
Subsequently, we prompted GPT-6 to provide a referee report for our final draft.
The report correctly pointed out that our original proof of \cref{lem:straightconf} had a flaw when the boundary of $W$ is disconnected.
The issue is related to the fact that principle eigenfunctions on the cylindrical prolongation of $W$ will concentrate on the component of $\partial W$ with the smallest eigenvalue and (undesirably) degenerate on the other cylinder regions.
The report suggested considering principle eigenfunctions of a shifted operator, an approach which we incorporated in the present proof of \cref{lem:straightconf}.
The rest of the proof structure was unchanged.
The report also suggested several other minor changes, which ranged from small technical errors to typographical mistakes, about half of which we adopted in the present draft.

\section{Parametrized conformal change}\label{sec:conformalchange}
\noindent In this section we show that the map (1) in \dref{diag:roadmap} is a weak equivalence, which follows directly from the following theorem and \cref{lem:wh-inclusion-criterion}.
Before doing so, we observe that we can adjust the normal vectors in a continuous fashion.
This follows from \cite[Proposition 3.5]{Ebert-Frenck_The-GromovLawsonChernysh-surgery-theorem}, the proof of which implies the the following:
\begin{prop}\label{prop:adjust-normal-vector}
  Let $\calX\subset\calR(W)$ be a subset invariant under diffeomorphisms fixing the boundary pointwise.
  We define for a fixed collar $\partial W\times(-\eps,0]$ with coordinates $(y,r)$ the subspace 
  \[\calX_c\coloneqq \left\{g\in\calX\ \left|\  \begin{matrix}
    t\mapsto (y,-t)\text{ is a unit speed geodesic orthogonal to }\partial W \\\text{for all }y\in \partial W\text{ and }t<\eps_0\le\eps\text{ for some }\eps_0<\eps\end{matrix}\right.\right\}.\]
  Then, the inclusion $\calX_c\embeds\calX$ is a weak homotopy equivalence.
\end{prop}
Therefore, we may assume from now on that we can work with a fixed collar $\partial W\times(-\eps,0]\subset W$, and that the vector $\partial_r$ is always an outward pointing unit normal vector field.
\medskip

\begin{theorem}[$(1)$ is a weak homotopy equivalence]\label{thm:(1)eq}
  Let $D$ be a compact Hausdorff space and let $g\colon D\to \calR^{\yamabe>0}_{\scal_\partial>0,\product}(W)$ be continuous.
  Then, there exists a deformation $G\colon [0,1]\times D\to \calR^{\yamabe>0}_{\scal_\partial>0,\product}(W)$ such that the following holds:
  \begin{enumerate}
    \item[\rm(I)] $G(0,\_)=g$.
    \item[\rm(II)] $G(1,d)\in \calR^{\psc}_{\product}(W)$ for all $d\in D$.
    \item[\rm(III)] If $g(d)\in \calR^{\psc}_{\product}(W)$, then $G(t,d)\in\calR^{\psc}_{\product}(W)$ for all $t\in[0,1]$.
  \end{enumerate}
  In particular, the inclusion 
  \[
  \calR^{\psc}_{\product}(W)\embeds\calR^{\yamabe>0}_{\scal_\partial>0,\product}(W)
  \]
  is a weak homotopy equivalence.
\end{theorem}

\begin{proof}
    Let $\partial W\times[-\eps,0]\subset W$ be a fixed topological collar.
    We note that for every $d\in D$ there exists an $\eps_0(d)$ such that 
  \[g(d)|_{}=g_\partial(d)+\dr^2\] 
  on $\partial W\times(-\eps_0,0]$.
  For $L>0$ we define the elongation of length $L$
  \begin{equation}\label{eq:definition-of-g_L-and-W_L}
    W_L=W\cup (\partial W\times[0,L])\qquad\text{ and }\qquad g_L(d)=g(d)\cup (g_\partial(d) + \dr^2).
  \end{equation}
  We have the following lemma, whose proof we postpone.
  \begin{lemma}\label{lem:straightconf}
    There exist constants $L_0>4$, $\sigma$, $C>0$, and for every $L\ge L_0$ there exists a continuous map $v_L\colon D\to C^\infty(W_L,(0,\infty))$ so that the following are satisfied:
    \begin{enumerate}
    \item $\scal(v_L(d)^{4/(n-2)}g_L(d))>0$ on $W_L$, and $\scal(v_L(d)^{4/(n-2)}g_L(d))\geq\sigma$ on $W_{L-1}\setminus W_{L/2+1}$,
    \item $C\geq v_L(d)\geq C^{-1}$ on $W_{L-1}\setminus W_{L/2+1}$,
    \item $|\partial_r v_L(d)|\leq \frac{C}{L}$ on $W_{L-1}\setminus W_{L/2+1}$.
    \end{enumerate}
  \end{lemma}
  \noindent 
  Let $\sigma$, $L_0$ and $C$ be as in \cref{lem:straightconf}.
  We choose $L\ge L_0$ large enough so that there exists a smooth function $\chi\colon[0,L]\to[0,1]$ with 
  \begin{align}\label{eq:chibounds}
    \chi|_{[0,L/2+1]}\equiv0,\quad \chi|_{[3L/4,L]}\equiv1,\quad 0\le\chi'\le \frac{C'}{L},\quad |\chi''|\leq \frac{C'}{L^2}
  \end{align}
  for some constant $C'$ depending only on $L_0>4$.
  Then, for $v_L$ as in \cref{lem:straightconf}, we define $u$ on the collar to be the interpolation of $v_L$ and $1$ given by
  \begin{equation}
    u(d)(x,r)\coloneqq (1-\chi(r))v_L(d)(x,r) + \chi(r),
  \end{equation}
  and we set $u(d)=v_L(d)$ on the complement.
  For ease of notation, we will omit the dependence on $d\in D$ in the following.
  Note that
  \begin{align}
    \begin{split}
      \Delta_gu{}&= \Delta_g((1-\chi)v_L + \chi)\\
       {}&= (1-\chi)\Delta_gv_L - 2\chi'\partial_rv_L - \chi''(v_L-1).
    \end{split}
  \end{align}
  The scalar curvature of $u^{4/(n-2)}g_L$ is given by
  \begin{align}\label{eq:scal(1)est}
    \begin{split}
      \scal_{u^{4/(n-2)}g_L} ={}& u^{-\frac{n+2}{n-2}}\left(\scal_{g_L}u - \frac{4(n-1)}{n-2}\Delta_{g_L}u\right)\\
        ={}& u^{-\frac{n+2}{n-2}}\Bigl[(1-\chi)\left(\scal_{g_L}v_L - \frac{4(n-1)}{n-2}\Delta_{g_L}v_L\right)+\chi\scal_{g_L}\\
        &\qquad\qquad+ \frac{8(n-1)}{n-2}\chi'\partial_rv_L + \frac{4(n-1)}{n-2}\chi''(v_L - 1)\Bigr]\\
        \geq{}& u^{-\frac{n+2}{n-2}}\Bigl[(1-\chi)v_L^{\frac{n+2}{n-2}}\scal_{v_L(d)^{4/(n-2)}g_L}+\chi\scal_{g_\partial}\\
        &\qquad\qquad - \frac{8(n-1)}{n-2}\chi'|\partial_r v_L| - \frac{4(n-1)}{n-2}|\chi''| |v_L - 1|\Bigr]
    \end{split}
  \end{align}

  \noindent We proceed in cases:
  
  \noindent{\bf{Case 1:}} $r\in[0,\tfrac{L}{2}+1]$.
  Here, $\chi\equiv0$ and so \eqref{eq:scal(1)est} becomes
  \begin{align}
      \scal_{u^{4/(n-2)}g_L}=\scal_{v_L^{4/(n-2)}g_L}>0,
  \end{align}
  by the first part of property \textit{(i)} of \cref{lem:straightconf}.

  \medskip

  \noindent{\bf{Case 2:}} $r\in\left[\tfrac{3L}{4},L\right]$.
  Here $\chi\equiv1$ and the estimate \eqref{eq:scal(1)est} becomes
  \begin{align}
      \scal_{u^{4/(n-2)}g_L}=\scal_{g_\partial},
  \end{align}
  which is uniformly bounded away from 0.

  \medskip

  \noindent{\bf{Case 3:}} $r\in\left[\tfrac{L}{2}+1,\tfrac{3L}{4}\right]$.
  Plugging $C\ge v_L\ge C^{-1}$, $\scal_{v_L(d)^{4/(n-2)}g_L}\ge \sigma$ and the estimates on $\chi$ and $\chi'$ from \eqref{eq:chibounds} into \eqref{eq:scal(1)est}, we obtain
  \begin{align}
  \begin{split}
      \scal_{u^{4/(n-2)}g_L}\geq{}&u^{-\frac{n+2}{n-2}}\Bigl[(1-\chi)v_L^{\frac{n+2}{n-2}}\scal_{v_L(d)^{4/(n-2)}g_L}+\chi\scal_{g_\partial}\\
        &\qquad\qquad - \frac{8(n-1)}{n-2}\chi'|\partial_r v_L| - \frac{4(n-1)}{n-2}|\chi''| |v_L - 1|\Bigr]\\
    \geq{}& u^{-\frac{n+2}{n-2}}\Bigl[(1-\chi)C^{-\frac{n+2}{n-2}}\sigma+\chi\scal_{g_\partial} \\
        &\qquad\qquad - \frac1L\left(\frac{8(n-1)}{n-2}\frac{C'C}{L} + \frac{4(n-1)}{n-2}\frac{C'C}{L}\right)\Bigr]\\
    \end{split}
\end{align}
Since $\frac{12(n-1)}{n-2}\frac{C'C}{L}\to 0$ for $L\to\infty$, this expression is bounded from above by some $C''>0$, independent of $L$.
We obtain
\begin{align}
    \scal_{u^{4/(n-2)}g_L}\geq{} u^{-\frac{n+2}{n-2}}\Bigl[(1-\chi)C^{-\frac{n+2}{n-2}}\sigma+\chi\scal_{g_\partial} -\frac{C''}{L}\Bigr].
\end{align}
Since $\scal_{g_\partial}$ is uniformly positive for all $d$, it follows that $\scal_{u^{4/(n-2)}g_L}>0$ for all sufficiently large $L$.
 
  \medskip

  Now that we have constructed desirable metrics on $W_L$, we must pull them back to $W$.
The first deformation used to construct $G$ as desired in \cref{thm:(1)eq} consists of prolonging the (geometric) collar of $W$.
 
  For this, let $\psi_t\colon[-\eps,\infty)\to [-\eps,\infty)$ be a continuous family of diffeomorphisms (see \cref{fig:family-of-stretching-diffeos}) such that
  \begin{enumerate}
    \item $\psi_0=\id$.
    \item $\psi_t'(r)=1$ for $|r|\le \frac\eps4$ and $|r|\ge\frac{3\eps}4$.
    \item $\psi_t(0)=t\cdot L$.
  \end{enumerate}
  \begin{figure}[ht]
    \begin{tikzpicture}
      \node at(0,0) {\includegraphics[width=.8\textwidth, trim=0 0 0 0, clip]{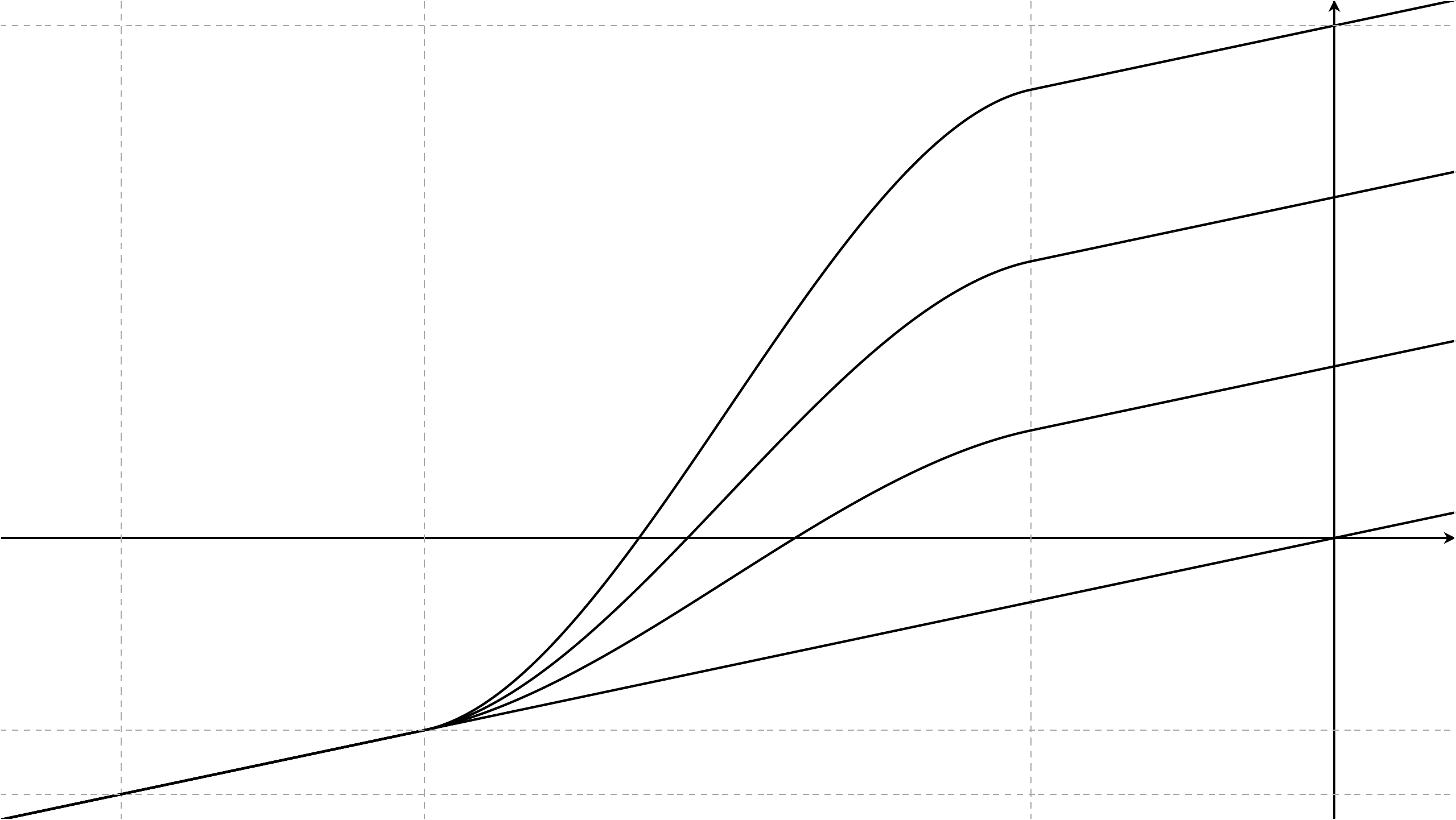}};
      \node at (-4,-0.6) {$-\eps$};
      \node at (-1.8,-0.6) {$-\frac{3\eps}4$};
      \node at (2.5,-0.6) {$-\frac\eps4$};
      \node at (5.5,-3) {$-\eps$};
      \node at (5.5,-2.2) {$-\frac{3\eps}4$};
      \node at (5.5,2.7) {$L$};
      \node at (3.5,-1.5) {$\psi_0$};
      \node at (3.5,-0.3) {$\psi_{1/3}$};
      \node at (3.5,0.9) {$\psi_{2/3}$};
      \node at (3.5,2.1) {$\psi_{1}$};
    \end{tikzpicture}
    \caption{The family of diffeomorphisms $\psi_t$.}\label{fig:family-of-stretching-diffeos}
  \end{figure}
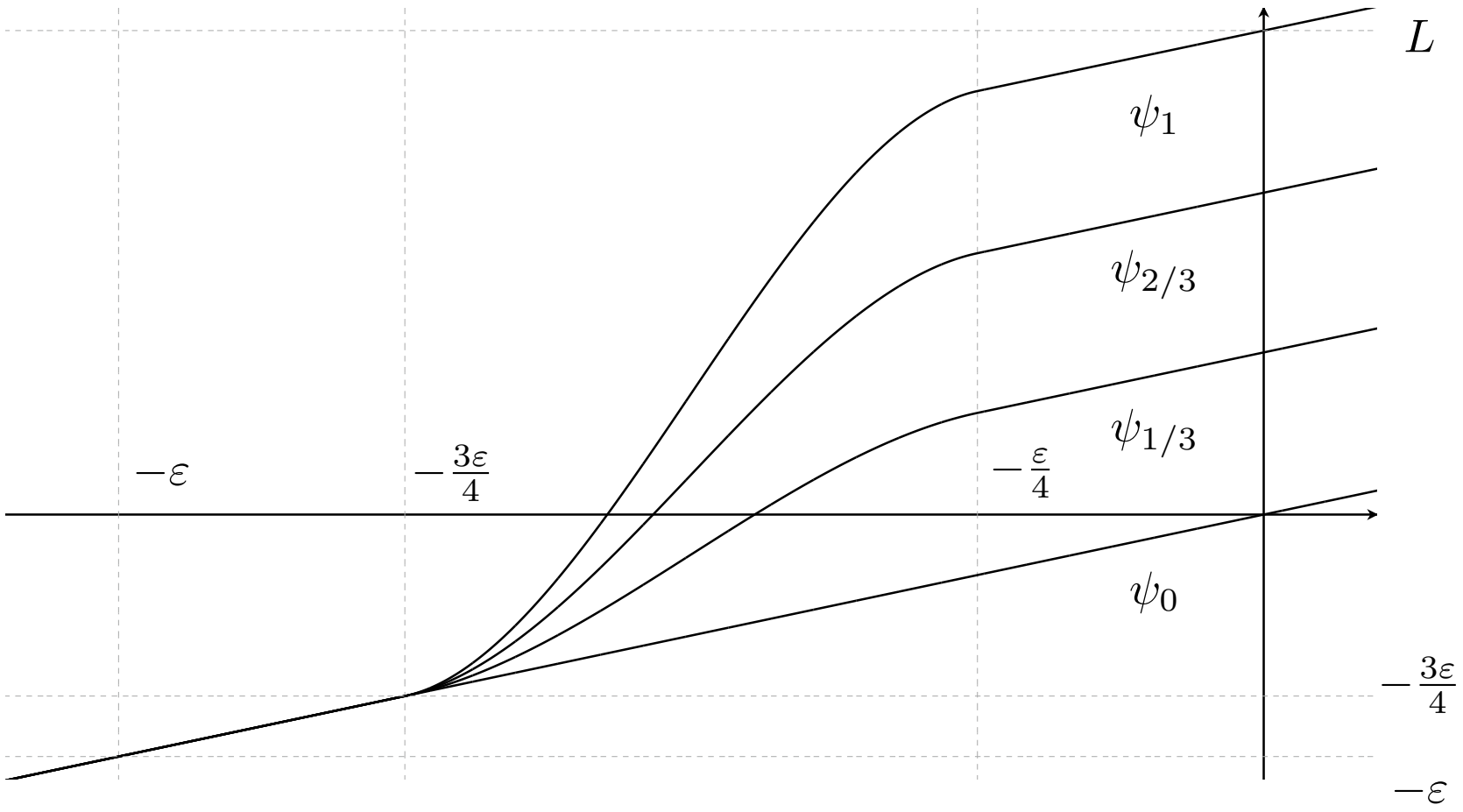
  \noindent We can now define a family of diffeomorphisms
  \[\Psi_t\colon W\to W\cup(\partial W\times[0,t\cdot L])\]
  given by $(x,r)\mapsto (x,\psi_t(r))$ on the collar and by the identity on its complement, which yields a continuous family of smooth diffeomorphisms by our assumptions on $\psi_t$.
  The second and final step is simply given by multiplying $g_L(d)$ by the conformal factor $u(d)^{4/(n-2)}$.
  Combining these, we define the desired deformation $G$ as follows:
  \begin{equation} 
    G(t,d) = \begin{cases}
      \Psi_{2t}^*\left(g(d)\cup (g_\partial(d) + \dr^2)\right) &\text{ if } t\leq \frac12\\
      \Psi_{1}^*\left(\bigl(1 + (2t-1)(u(d)-1)\bigr)^{\frac{4}{n-2}}g_L(d)\right) &\text{ if } t\geq \frac12\\
    \end{cases}.
  \end{equation}
  Obviously, $G(0,d)=g(d)$, so property (I) is satisfied.
  Moreover, 
  \[G(1,d)=\Psi_1^*\bigl(u(d)^{4/(n-2)}g_L(d)\bigr),\]
  has positive scalar curvature and product structure near the boundary since $u(d)$ is equal to 1 near the boundary and by our choice of $\Psi_t$, so property (II) holds as well.
  Finally, if $g(d)$ has positive scalar curvature, then so does $g_L(d)$, and \cref{lem:convexity-of-positive-conformal-factors} implies that $\bigl(1 + (2t-1)(u(d)-1)\bigr)^{\frac{4}{n-2}}g_L(d)$ also has positive scalar curvature for all $t\in[1/2,1]$.
It follows that $G$ satisfies property (III).
  This finishes the proof of \cref{thm:(1)eq} modulo \cref{lem:straightconf}.

\end{proof}

Let us now turn to the proof of \cref{lem:straightconf}.
The function in the Lemma is ultimately the principal eigenfunction $v_L$ of the conformal Laplacian 
\[\mathcal{L}_g\coloneqq -c_n\Delta_g + \scal_g\]
with Neumann boundary conditions, where $c_n\coloneqq \tfrac{4(n-1)}{n-2}$.
To obtain decay and boundedness of this eigenfunction, a separation of variables argument is employed.
This argument is broken down into several claims.
\cref{c:evalgapdecay} provides a quantitative way in which the Neumann eigenvalue of $W_L$ converges to that of the slice as $L$ goes to infinity.
Then the separation of variables is carried out on the cylindrical region $W_L\setminus W$ in the eigenfunction basis of the slice.
By \cref{c:evalgapdecay}, the lowest mode in this expansion is a cosine function of $r$ and the higher modes each decay exponentially.
The goal of the proof is to show that the higher modes are negligible and that the lowest mode is large.
\cref{claim:higher-modes-and-bulk-are-bounded} proves that the higher modes contribute little to $v_L$ in an $L^2$ sense, and that the bulk portion $W$ also carries little of the $L^2$ norm of $v_L$.
\cref{claim:first-mode-is-uniformly-positive} uses this to show that the lowest mode is the primary component of $v_L$, and is hence bounded away from 0 on the latter half of the cylinder, $W_L\setminus W_{L/2}$.
The $L^2$-smallness of the higher modes is upgraded to $C^2$-smallness in \cref{c:c2decayofhighermodes} using standard elliptic estimates, after which \cref{lem:straightconf} shortly falls.

\begin{proof}[Proof of \cref{lem:straightconf}]
One would like to choose $v_L$ as the principle Neumann eigenfunction of the conformal Laplacian of $(W_L,g_L)$. However, if this eigenvalue is smaller than the principle eigenvalue of the slice operator $\mathrm{L}_{g_\partial(d)}:=-c_n\Delta_{g_\partial(d)}+\scal_{g_\partial(d)}$, $v_L$ will concentrate on $W$ and fail to have a uniform lower bound. Similarly, if a principle eigenvalues of component's of $\partial W$ are different, then $v_L$ will degenerate on the components with larger eigenvalues. To account for this, we will consider an auxillary operator which evens out all of these eigenvalues. To this end, we denote the connected components of $\partial W$ by $\partial W=\bigcup_{j=1}^m Y_j$, and consider the associated slice operators and principle eigenvalues
\begin{align}
    \mathrm{L}_{g_\partial(d)|_{Y_j}}:=-c_n\Delta_{g_\partial(d)|_{Y_j}}+\scal_{g_\partial(d)|_{Y_j}},\quad\quad \mu_{1,j}=\lambda_1(\mathrm{L}_{g_\partial(d)|_{Y_j}})
\end{align}
with positive eigenfunctions $\phi_{1,j}$, normalized so that $||\phi_{1,j}||_{L^2(Y_j)}=1$. Note that $\phi_{1,j}$ and $\mu_{1,j}$ depend on $d$, though we suppress that in our notation. Set 
\[
\mu_*=\frac12 \min_{d\in D}\{\lambda_1^N(\mathcal{L}_{g(d)}),\mu_{1,1},\dots,\mu_{1,m}\},
\]
which we note is strictly positive.

\medskip

Next, fix a smooth cutoff function $\alpha:[0,\infty)\to[0,1]$ so that $\alpha\equiv0$ on a neighborhood of $0$ and $\alpha\equiv 1$ on $[1,\infty)$. Then set
\[
f(r,y)=\alpha(r)(\mu_{1,j}-\mu_*)
\]
on $Y_j\times[0,L]\subset W_L$, and extend $f$ by $0$ to the remainder of $W_L$. We now focus on the shifted conformal Laplacian
\begin{equation}
    \mathcal{L}_{L,d}^f:=\mathcal{L}_{g_L(d)}-f
\end{equation}
and the corresponding slice operators
\begin{equation}
    \mathrm{L}_{j,d}^{f(r)}:=\mathrm{L}_{g_\partial(d)|_{Y_j}}-f(r)
\end{equation}
on $Y_j\times\{r\}$, which is independent of $r$ for $r\geq1$.
Notice that the principle eigenvalue of $\mathrm{L}_{j,d}^{f(r)}$ is just the shifted value
\begin{equation}\label{e:sliceeigenvalue}
    \lambda_1(\mathrm{L}_{j,d}^{f(r)})=\mu_j-\alpha(r)(\mu_{1,j}-\mu_*)\geq\mu_*,
\end{equation}
with principle eigenfunctions equal to the unshifted operators' eigenfunctions $\phi_{1,j}$.
Importantly, $\lambda_1(\mathrm{L}_{j,d}^{f(r)})$ is equal to $\mu_*$ for all $r\geq1$ and $j=1,\dots, m$.

\medskip

Next, we investigate the eigenvalues of $\mathcal{L}_{L,d}^f$, which can be expressed in terms of the Reighley quotient
\[
\lambda_1^N(\mathcal{L}_{L,d}^f)=\inf_{u\in H^1(W_L)}\frac{\int_{W_L}\left(c_n|\nabla u|^2+(\scal_{g(d)}-f)u^2\right) dV}{\int_{W_L}u^2dV}.
\]
Now, for $L>0$ and any $u\in H^1(W_L)$, we can split the integrals in the Reighley quotient into their $W$ and $W_L\setminus W$ pieces to find
\begin{align}\label{e:mainevalest}
\begin{split}
    &\int_{W_L}\left(c_n|\nabla u|^2+(\scal_{g(d)}-f)u^2\right)dV-\mu_*\int_{W_L}u^2dV\\
    {}&=\int_W\left(c_n|\nabla u|^2+\scal_{g(d)}u^2\right)dV-\mu_*\int_{W}u^2dV\\
    {}&+\int_{W_L\setminus W}\left(c_n(|\nabla^{\partial W} u|^2+|\partial_ru|^2)+(\scal_{g(d)}-f)u^2\right)dV-\mu_*\int_{W_L\setminus W}u^2dV\\
    {}&\geq \left(\min_D\{\lambda_1^N(\mathcal{L}_{g(d)})\}-\mu_*\right)\int_Wu^2dV  \\
    {}&+\sum_{j=1}^m\int_0^L\left[\int_{Y_j}\left(c_n|\nabla^{Y_j}u|^2+(\scal_{Y_j}-f)u^2\right)dA-\mu_*\int_{Y_j}u^2dA\right] dr\\
    {}&\geq \frac12\min_D\{\lambda_1^N(\mathcal{L}_{g(d)})\}\int_Wu^2dV+\sum_{j=1}^m\int_0^L\left[(\lambda_1(\mathrm{L}_{j,d}^{f(r)})-\mu_*)\int_{Y_j}u^2dA\right]dr\\
    &\geq0
    \end{split}
\end{align}
where we have used the definition of $\mu_*$ and the slice eigenvalue inequality \eqref{e:sliceeigenvalue}.
By taking the infimum of inequality \eqref{e:mainevalest} over all nonzero $u$, the principle eigenvalue of the shifted operator on $W_L$ is bounded away from 0 
\begin{equation}\label{e:mainevalest2}
    \lambda_L^N:=\lambda_1^N(\mathcal{L}_{L,d}^f)\geq\mu_*>0
\end{equation}
for all $d\in D$.

\begin{claim}\label{c:evalgapdecay}
    There is a constant $C_1>0$ such that for all $d\in D$ and $L\ge 2$ we have
\begin{equation}\label{e:evalgapdecay}
    0\leq \lambda^N_L-\mu_*\leq \frac{c_n\pi^2}{4}\frac{1}{(L-1)^2}.
\end{equation}
\end{claim}

\begin{proof}[Proof of \cref{c:evalgapdecay}]
The lower bound was established in \eqref{e:mainevalest2}. For the upperbound, we employ a test function for the Reighley quotient of $\mathcal{L}_{L,d}^f$ which takes the form
\[
u(r,y)=\phi_{1,1}(y)\Psi(r),\quad \text{where}\quad \Psi(r)=\sin\left(\frac{\pi (r-1)}{2(L-1)}\right)
\]
on $Y_1\times[1,L]\subset W_L$ and equals $0$ elsewhere. 
Using the fact that $\psi_{1,1}$ is a normalized eigenfunction for the slice, we compute
\begin{align}\begin{split}
    \lambda_L^N&\leq \frac{\int_1^L\int_{Y_1}\left(c_n\Psi^2|\nabla^{Y_1}\phi_{1,1}|^2+c_n\phi_{1,1}^2(\Psi')^2+(\scal_{Y_1}-f)\phi_{1,1}^2\Psi^2\right)dAdr}{\int_1^L\int_{Y_1}\phi_{1,1}^2\Psi^2dAdr}\\
    {}&=\frac{\int_1^L\Psi^2\lambda_1(\mathrm{L}_{1,d}^{f(r)})dr+c_n\int_1^L(\Psi')^2dr}{\int_1^L\Psi^2dr}\\
    {}&=\mu_*+c_n\frac{\pi^2}{4(L-1)^2},
    \end{split}
\end{align}
where we have used the fact that $\lambda_1(\mathrm{L}_{1,d}^{f(r)})=\mu_*$ for $r\geq1$. The claim follows.
\end{proof}

Next, let $v_L$ be the positive principal eigenfunction satisfying
\begin{equation}
    \begin{cases}
    \mathcal{L}_{L,d}^fv_L=\lambda^N_{L}v_L&\text{ in }W_L\\
    \partial_rv_L=0&\text{ on }\partial W_L\\
    \int_{W_L}v_L^2dV=L-1
    \end{cases},
\end{equation}
which we note depends continuously on the parameter $d$, see for example \cite[Appendix B]{Antonelli-Frenck-Hanke_spaces-of-metrics-with-positive-spectral-scalar-curvature}.
We claim that $v_L$ satisfies properties (i)--(iii) of \cref{lem:straightconf} for sufficiently large $L$, in a manner independent of $d\in D$.
To accomplish this, we will employ a separation of variables argument.

\medskip

For $j=1,\dots,m$, let $\{\phi_{k,j}\}_{k\in\mathbb{N}}$ be a Hilbert basis of eigenfunctions for the shifted slice operators $\mathrm{L}_{j}^{f(1)}$ on $Y_j$ with associated eigenvalues $\{\mu_{k,j}\}_{k\in\mathbb{N}}$ increasing in $k$, normalized by $\int_{Y_j}\phi_{k,j}^2dA=1$.
Note that $\mu_{1,j}=\mu_*$ and $\phi_{1,j}$ agrees with our previously introduced notation. While $\phi_{1,j}$ depends continuously on $d\in D$, this is not necessarily true for $\phi_{k,j}$, $k\ge2$.
However, this will not be relevant as we only these higher eigenvalues in intermediate steps which ultimately estimate objects which are continuously dependent on $d\in D$, namely $v_L$.
On each component $Y_j\times[1,L]$ of the region $W_L\setminus W_1$, we may write
\begin{align}
    v_L(y,r)=\sum_{k=1}^\infty a_{k,L,j}(r)\phi_{k,j}(y)
\end{align}
for some smooth functions $a_{k,L,j}$ on $[1,L]$.
Using the eigenvalue equation for $v_L$ on $Y_j\times[1,L]$ where $g_L=g_{Y_j} + \dr^2$, we find
\begin{align}
    \begin{split}
        \sum_{k=1}^\infty \lambda_L^Na_{k,L,j}\phi_{k,j} = \lambda_L^N v_L ={}& -c_n\Delta_g v_L + (\scal_g-f) v_L\\
            ={}& -c_n\left(\frac{\partial^2}{\partial r^2} v_L + \Delta_{g_{Y_j}} v_L\right) + (\scal_{g_{Y_j}}-f)v_L \\
            ={}& \sum_{k=1}^\infty -c_na_{k,L,j}''\phi_{k,j} + a_{k,L,j}\mathrm{L}^{f(r)}_{j,d}\phi_{k,j}\\
            ={}& \sum_{k=1}^\infty -c_na_{k,L,j}''\phi_{k,j} + a_{k,L,j}\mu_{k,j}\phi_{k,j}
    \end{split}
\end{align}
It follows that for all $k\ge1$, we have
\begin{equation}
    \begin{cases}
        -a_{k,L,j}''=c_n^{-1}(\lambda_L^N-\mu_{k,j})a_{k,L,j}\\
        a'_{k,L,j}(L)=0
    \end{cases}
\end{equation}
where we have used the Neumann conditions on $v_L$.

\medskip

To proceed, recall that \cref{c:evalgapdecay} implies that $\lambda_L^N\geq\mu_*$ for all $L$.
Using the simplicity of the principle eigenvalues, we note that $\mu_{\mathrm{gap}}:=\min_j\mu_{2,j}-\mu_*$ is independent of $L$ and bounded away from $0$ independent of $d\in D$. Since $\lambda^N_L\to\mu_*$ as $L\to\infty$ by \cref{c:evalgapdecay}, there is an $L_1\geq2$ so that for all that the uniform lower bound $\mu_{k,j}-\lambda_L^N\geq\mu_\mathrm{gap}/2$ holds for all $k\geq2$ and all $L\geq L_1$.
From now on, we will assume that $L$ lies in this range. These observations imply
\begin{equation}
    a_{k,L,j}(r)=\begin{cases}c_{k,L,j}\cosh\left((r-L)A_{k,j}(L)\right)&\text{ for }k\geq2\\
    c_{1,L,j}\cos\left((r-L)A_{1,j}(L)\right)&\text{ for }k=1
    \end{cases},
\end{equation}
where 
\begin{equation}\label{eq:akdefinition}
    A_{k,j}(L)=\begin{cases}
        \sqrt{c_n^{-1}(\mu_{k,j}-\lambda_L^N)}&\text{ for }k\geq2\\
        \sqrt{c_n^{-1}(\lambda_L^N-\mu_*)}&\text{ for }k=1
    \end{cases}
\end{equation}
and $c_{k,L,j}$ are some constants.
The above assumption $L\geq L_1$ implies the uniform lower bound $A_{k,j}(L)\geq\sqrt{c_n^{-1}\mu_\mathrm{gap}/2}$ for all $k\geq2$.
In what follows, we will omit the dependence of $A_{k,j}(L)$ on $L$, simply writing $A_{k,j}$.

\medskip

The goal is now to show that the higher modes of $v_L$ on $W_L\setminus W_1$ defined by
\begin{equation}
    w_L:=v_L-a_{1,L,j}\phi_{1,j}=\sum_{k=2}^\infty a_{k,L,j}\phi_{k,j},\quad\text{ on }Y_j\times[1,L]
\end{equation} 
tend to zero in $C^{2}(W_L\setminus W_{L/2})$ as $L\to\infty$, that the ground modes $a_{1,L,j}$ are uniformly bounded above and away from 0 on $W_L\setminus W_{L/2}$, and that $L|a_{1,L,j}'|\leq C$ on $W_L\setminus W_{L/2}$ for some $C$ independent of $L$ and $d\in D$. The next step is to control the $L^2$ norm of the higher modes $w_L$ on the cylindrical portion of $W_L$ and the $L^2$ norm of $v_L$ on the bulk region $W$.

\begin{claim}\label{claim:higher-modes-and-bulk-are-bounded}
    There is a constant $C_3$ independent of $L\geq L_1$ so that 
    \begin{align}
        \int_{W_L\setminus W_1}w_L^2dV<\frac{C_3}{L}\qquad\text{and}\qquad \int_{W_1} v_L^2dV<\frac{C_3}{L}
    \end{align}
    for all $d\in D$.
\end{claim}
\begin{proof}[Proof of \cref{claim:higher-modes-and-bulk-are-bounded}]

We first claim that $\lambda_1^N-\mu_*$ is uniformly bounded away from $0$ for all $d\in D$. To see this, we use the top equality of \eqref{e:mainevalest} for any $u\in H^1(W_1)$ to find
\begin{align}\label{eq:lambda1claimL^2}
\begin{split}
    &\int_{W_1}\left(c_n|\nabla u|^2+(\scal_g-f)u^2\right)dV-\mu_*\int_{W_1}u^2dV\\
    &\geq(\min_D\lambda_0^N-\mu_*)\int_{W}u^2 dV+c_n\int_{W_1\setminus W}|\partial_r u|^2dV\\
    &\geq0.
\end{split}
\end{align}
Now we can see that the principal Neumann eigenvalue $\lambda_1^N$ is strictly greater than $\mu_*$, because otherwise an eigenfunction would achieve equality in \eqref{eq:lambda1claimL^2}. Since $\lambda_0^N>\mu_*$, such an eigenfunction would vanish on $W$ and have vanishing $r$ derivative on $W_1\setminus W$, hence vanish entirely. It follows that $\min_D\lambda_1^N-\mu_*$ is bounded away from $0$.

\medskip

Computing from the Reighley quotient,
\begin{align}\label{eq:bulkandhighermain}
\begin{split}
    (\lambda_L^N-\mu_*)(L-1)&\geq\int_{W_1}\left(c_n|\nabla v_L|^2+(\scal_{g}-f)v_L^2\right)dV-\mu_*\int_{W_1}v_L^2dV\\
    {}&+\sum_{j=1}^m\sum_{k=2}^\infty\int_1^L\left(c_n|a_{k,L,j}'|^2+(\mu_{k,j}-\mu_*)a_{k,L,j}^2\right)dr\\
    {}&\geq (\lambda_1^N-\mu_*)\int_{W_1}v_L^2dV+(\min_{j}\mu_{2,j}-\mu_*)\int_{W_L\setminus W_1} w_L^2dV.
    \end{split}
\end{align}
Notice that $\mu_{2,j}-\mu_*\geq \mu_{\mathrm{gap}}$, which is uniformly bounded away from 0. Now \cref{c:evalgapdecay} bounds the left side and shows that there is a constant $C$ independent of $d$ and $L$ so that
\[
\int_{W_1}v_L^2dV+\int_{W_L\setminus W_1}w_L^2dV\leq \frac{C}{L},
\]
where we have used the definite lower bounds of $\lambda_1^N-\mu_*$ and $\mu_{1,j}$.
\end{proof}

As a consequence of \cref{claim:higher-modes-and-bulk-are-bounded}, the $L^2$ norm of the lowest mode of $v_L$ over the cylinder dominates in the sense that
\begin{equation}\label{eq:a1LoverLcongergesto1}
\frac{\int_{W_L\setminus W_1}(v_L-w_L)^2dV}{L-1}\to1
\end{equation}
as $L\to\infty$. Explicitly computing this integral shows that
\begin{equation}\label{eq:preclaim5limit}
\sum_{j=1}^m\frac{c_{1,L,j}^2}{2}\left(1+\frac{\sin(2(L-1)A_{1,j})}{2(L-1)A_{1,j}}\right)\to1
\end{equation}
as $L\to\infty$.
This observation is the key step in the following pointwise bounds for $a_{1,L,j}$.

\medskip

\begin{claim}\label{claim:first-mode-is-uniformly-positive}
    There exist constants $L_2>2$ and $C_4$ so that for all $L\geq L_2$ and $d\in D$, the following hold for $t\in[L/2,L]$ and $j=1,\dots, m$:
    \begin{enumerate}
        \item $C_4^{-1}\leq a_{1,L,j}(r)\leq2$,
        \item $|a_{1,L,j}'(r)|<C_4/L$.
    \end{enumerate}
\end{claim}
\begin{proof}[Proof of \cref{claim:first-mode-is-uniformly-positive}]

Noting that $-\frac14\leq\sin(x)/x\leq1$ for all $x\geq0$, equation \eqref{eq:preclaim5limit} implies there is an $L_2\geq2$ so that
\begin{equation}\label{eq:sumc_1^2}
    \frac12\leq\sum_{j=1}^m c_{1,L,j}^2\leq 4
\end{equation}
for all $L\geq L_2$. This implies the claimed upper bound in item \textit{(i)}. 

\medskip

Since $a_{1,L,j}(1)=c_{1,L,j}\cos(A_{1,j}(L-1))$ and $A_{1,j}$ is independent of $j$, to compare the values of $c_{1,L,j}$ for different $j$, it suffices to compare the values of $a_{1,L,j}(1)$. By the Harnack inequality on $W_1$, there is a $C$ so that
\[
\sup_{W_1}v_L\leq C\inf_{W_1}v_L,
\]
where $C$ may be chosen independent of $d\in D$ and $L$ due the fact that the coefficients of $\mathcal{L}^f_{L,d}$ are uniformly controlled on $W_1$.
Note that $a_{1,L,j}(1)=\int_{Y_j\times\{1\}}v_L\phi_{1,j}dA$, and that $\int_{Y_j}\phi_{1,j}dA$ is bounded above and away from 0 uniformly in $d\in D$ and $j$.
Using this observation with the Harnack inequality at $Y_{j_1}\times\{1\}$ and $Y_{j_2}\times\{1\}$ shows
\[
\frac{1}{C'}\leq \frac{a_{1,L,j_1}(1)}{a_{1,L,j_2}(1)}\leq C'
\]
for a $C'$ independent of $d\in D$ and $L$. It follows that 
\[
\sum_{j'=1}^m c_{1,L,j'}^2\leq m\cdot (C')^2 c_{1,L,j}^2
\]
for any $j=1,\dots m$, and so the estimate \eqref{eq:sumc_1^2} implies
\[
\frac{1}{C'\sqrt{2m}}\leq c_{1,L,j}
\]
for all $j$. Recalling that $0\leq A_{1,j}\leq\frac{\pi}{2(L-1)}$ from \cref{c:evalgapdecay}, when $r\geq L/2$ we have
\[
0\leq A_{1,j}(L-r)\leq\frac{\pi}{3}
\]
and so $a_{1,L,j}\geq\frac12 c_{1,L,j}$ on $W_L\setminus W_{L/2}$, as desired.

\medskip

For the derivative of $a_{1,L,j}$, note that \cref{c:evalgapdecay} implies $|A_1|\leq 2\sqrt{C_1}/L$ for all $L\geq 2$. Using this and part \textit{(i)}, we directly estimate
\begin{equation}
    |a_{1,L,j}'(r)|=|c_{1,L,j}A_{1,j}\sin(A_{1,j}(r-L))|\leq 2\sqrt{C_1}/L.\qedhere
\end{equation}\qedhere
\end{proof}

The following claim shows that the higher modes of $v_L$ decay exponentially in a $C^2$ sense on the outer half of the cylindrical region of $W_L$.
\begin{claim}\label{c:c2decayofhighermodes}
    There are constants $L_3>4$, $C_5>0$, and $b>0$ so that the higher modes satisfy
    \[
    \|w_L\|_{C^{2}(W_{L-1}\setminus W_{L/2+1})} <C_5e^{-bL}
    \]
    for all $L\geq L_3$ and $d\in D$.
\end{claim}
\begin{proof}
On the interval $[L/2,L]$, we can make the elementary estimate for $k\geq2$
\begin{align}
\cosh(A_{k,j}(L-r)){}&\leq 2 e^{-A_{k,j}(L/2-1)}\cosh(A_{k,j}(L-r+(L/2-1))).
\end{align}
Squaring, integrating, and shifting, it follows that
\begin{align}\begin{split}
    \int_{L/2}^L\cosh^2(A_{k,j}(L-r))dr&\leq 4e^{-A_{k,j}(L-2)}\int_1^{L/2+1}\cosh^2(A_{k,j}(L-r))dr\\
    &\leq 4e^{-A_{k,j}(L-2)}\int_1^L\cosh^2(A_{k,j}(L-r))dr\\
    {}&\leq4e^{-b(L-2)}\int_1^L\cosh^2(A_{k,j}(L-r))dr
    \end{split}
\end{align}
for some $b>0$ independent of $d$ and $L$, using the fact that $A_{k,j}$ is uniformly bounded away from 0 for all $L\geq L_1$, $k\geq2$, and $d\in D$, which follows from the discussion below \eqref{eq:akdefinition}. Summing the above integrals, we obtain
\begin{align}
    \begin{split}
        \|w_L\|_{L^2(W_L\setminus W_{L/2})}^2
        &\leq 4e^{-b(L-2)}\|w_L\|_{L^2(W_L\setminus W_1)}^2\\
        &\leq C_3e^{-b(L-2)}
    \end{split}
\end{align}
where we have used \cref{claim:higher-modes-and-bulk-are-bounded}.

\medskip

Recalling that $w_L$ satisfies 
\begin{align}
    -c_n\Delta w_L=\lambda^N_L w_L-(\scal_{g_L}-f)w_L
\end{align} 
on $W_L\setminus W$, we may apply the standard interior H{\"o}lder elliptic estimate \cite[Theorem 8.24]{GilbargTru} to $w_L$. In particular, for any $\alpha\in(0,1)$, the $C^{0,\alpha}$-norm on any small enough ball $B$ lying in $W_{L-1}\setminus W_{L/2+1}$ is bounded as
\[
\|w_L\|_{C^{0,\alpha}(B)}\leq C_6\| w_L\|_{L^2(W_L\setminus W_{L/2})}\leq C_7 e^{-Lb}
\]
where $C_6,C_7$ depend only on $g_\partial(d)$, and where we have used our $L^2$ estimate above. This establishes the $C^0$ decay. Now interior Schauder estimates for the $C^{2,\alpha}$-norm of $w_L$ imply the desired $C^1$ and $C^2$ decay. The constant $C_7$ may be chosen independent of $d\in D$ since the constants appearing in the elliptic estimates used above depend continuously on the metric in the $C^2$ topology.
\end{proof}

Now we are ready to finally establish the properties in \cref{lem:straightconf}, which we recall for convenience: 
\begin{enumerate}
\item $\scal(v_L(d)^{4/(n-2)}g(d))>0$ on $W_L$, and $\scal(v_L(d)^{4/(n-2)}g(d))\geq\sigma$ on $W_{L-1}\setminus W_{L/2+1}$,
\item $C\geq v_L(d)\geq C^{-1}$ on $W_{L-1}\setminus W_{L/2+1}$,
\item $|\partial_r v_L(d)|\leq \frac{C}{L}$ on $W_{L-1}\setminus W_{L/2+1}$.
\end{enumerate}
For property \textit{(ii)}, we write $v_L=a_{1,L,j}\phi_{1,j}+w_L$ on $Y_j\times[1,L]$ and use \cref{claim:first-mode-is-uniformly-positive} part \textit{(i)} with \cref{c:c2decayofhighermodes} to find
\[
C_4^{-1}\min_{Y_j}\phi_{1,j} -C_5e^{-bL}\leq v_L\leq 2\max_{Y_j}\phi_{1,j}+C_5e^{-bL}
\]
on $W_{L-1}\setminus W_{L/2+1}$. Since $\phi_{1,j}$ is positive and independent of $L$, it follows that property \textit{(ii)} holds for sufficiently large $L$ independent of $d\in D$. The derivative bound in property \textit{(iii)} holds by a similar argument, using the fact that $e^{-bL}$ decays faster than $1/L$. To establish property \textit{(i)}, we compute
\[
\scal(v_L^{4/(n-2)}g_L)=v_L^{-(n+2)/(n-2)}\mathcal{L}_{g_{L}}v_L=(\lambda^N_L+f)v_L^{-4/(n-2)}
\]
which is positive on all of $W_L$ and uniformly bounded away from 0 uniformly in $L$ and $d\in D$ on $W_{L-1}\setminus W_{L/2+1}$ for sufficiently large $L$ due to the previously established property \textit{(ii)} and the fact that $\lambda^N_L$ is positive and bounded away from $0$ independent of $L$ and $d\in D$.
\end{proof}

\section{Straightening the metric near the boundary}\label{sec:straightening}
In this section we show that the map (2) from \dref{diag:roadmap} is a weak equivalence.
To this end we prove the following lemma:
\begin{lemma}[(2) is a weak homotopy equivalence]\label{lem:straightening}
  Let $D$ be a compact Hausdorff space and let $g\colon D\to \calR^{\yamabe>0}_{\two=0, \scal_\partial>0}(W)$ be a continuous map.
  Then there exists a continuous deformation $G\colon [0,1]\times D\to \calR^{\yamabe>0}_{\two=0,\scal_\partial>0}(W)$ such that the following hold:
  \begin{enumerate}
    \item $G(0,\_)=g$.
    \item $G(1,d)\in \calR^{\yamabe>0}_{\scal_\partial>0, \product}(W)$ for all $d\in D$.
    \item If $g(d)\in \calR^{\yamabe>0}_{\scal_\partial>0, \product}(W)$ for some $d\in D$, then $G(t,d)\in\calR^{\yamabe>0}_{\scal_\partial>0, \product}(W)$ for all $t\in[0,1]$.
  \end{enumerate}
  In particular, the inclusion 
  \[
    \calR^{\yamabe>0}_{\product, \scal_\partial>0}(W)\embeds \calR^{\yamabe>0}_{\two=0, \scal_\partial>0}(W)
  \]
  is a weak homotopy equivalence.
\end{lemma}

\begin{proof}
  Our entire deformation will take place inside the collar of $W$, so we will restrict to the case that $W = \partial W\times(-1,0]$ and we will ensure that the deformation is constant away from $\partial W\times\{0\}$.
  We define the family
  \[
    \tilde g(d)\coloneqq g_\partial(d)+\dr^2
  \]
  of product metrics on $\partial W\times(-1,0]$.
  The deformation consists of two steps: First we perform a conformal change supported in a neighborhood of the boundary to arrange for $\scal_{g(d)}|_{\partial W} = \scal_{g_\partial(d)}$.
  Afterwards, we linearly interpolate to the product metric $\tilde g(d)$ in a small enough neighborhood of the boundary.

  \medskip
  
  Fix a choice of $\zeta\in(0,\tfrac14)$ so that 
  \begin{equation}
      \frac1{2c_n} (2\zeta)^2(\scal_{g(d)}|_{\partial W}-\scal_{g_\partial(d)})>-\frac12
  \end{equation}
  for all $d\in D$.
  To perform the conformal adjustment, fix a cut-off function $\eta:(-1,0]\to[0,1]$ so that $\eta(r)=0$ for $r<-2\zeta$ and $\eta(r)=1$ for $r>-\zeta$. 
  For $(x,r)\in\partial W\times(-1,0]$ and $c_n\coloneqq\tfrac{4(n-1)}{n-2}$ we define
  \[
  u_{t,d}(x,r)=1+\frac1{2c_n} tr^2(\scal_{g(d)}|_{\partial W}-\scal_{g_\partial(d)})\eta(r)\]
  and
  \begin{equation}
  G(t,d)=u_{t,d}^{\frac{4}{n-2}}g(d).
  \end{equation}
  Note that for every $d\in D$ and every $t\in[0,1]$ the 1-jet of $G(t,d)$ on the boundary are unchanged and the scalar curvature of $G(1,d)$ on $\partial W$ is equal to the scalar curvature of its restriction to the boundary.

  \medskip
  
  To interpolate between $G(1,d)$ and $\tilde g(d)$, we construct for $\delta>0$, a cutoff function $w_\delta\colon(-1,0]\to [0,1]$ with the following properties, see \cref{fig:cutoff}:
  \begin{enumerate}
    \item $w_\delta(r)\equiv\begin{cases}
      1&\text{ for } r>-\frac1\delta\exp\left(-\frac{20}{\delta}\right)\eqqcolon \eps(\delta)\\
      0&\text{ for } r<-\delta
    \end{cases}$.
    \item $|r\cdot w_{\delta}'(r)|<\delta$ for all $r$.
    \item $|r^2\cdot w_{\delta}''(r)|<\delta$ for all $r$.
  \end{enumerate}
  \begin{figure}[ht]
    \scalebox{.8}{
    \begin{tikzpicture}
      \node[xscale=-1] at (0,0) {\includegraphics[width=.8\textwidth]{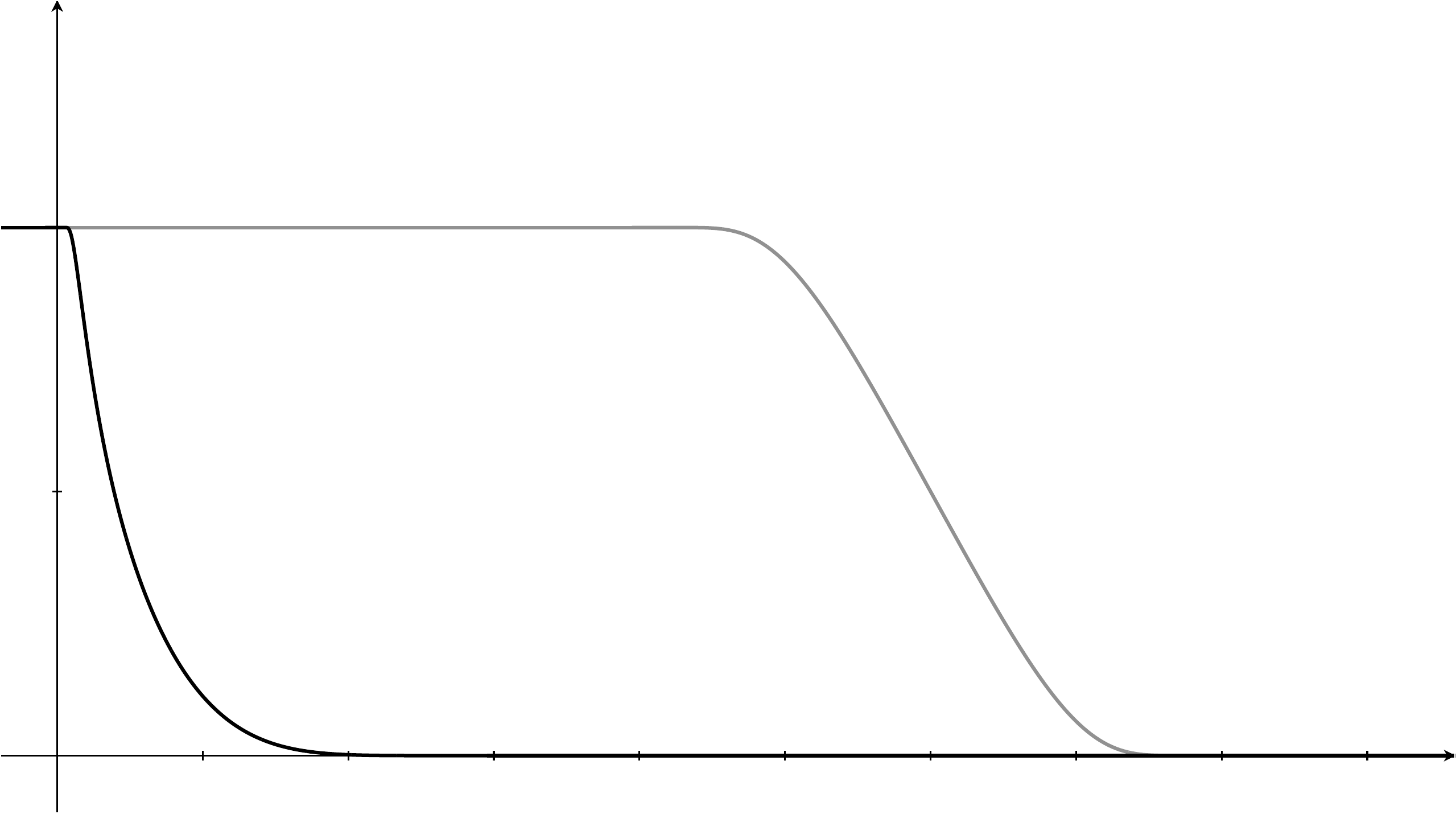}};
      \node at (-2,0) {$w$};
      \node at (3.8,0) {$w_\delta$};
      \node at (2.5,-3) {$-\delta$};
      \node at (4.5,-3) {$-\varepsilon$};
    \end{tikzpicture}}
    \caption{The cutoff function $w_\delta$ obtained as the reparametrization of a fixed cutoff function $w$.}\label{fig:cutoff}
  \end{figure}
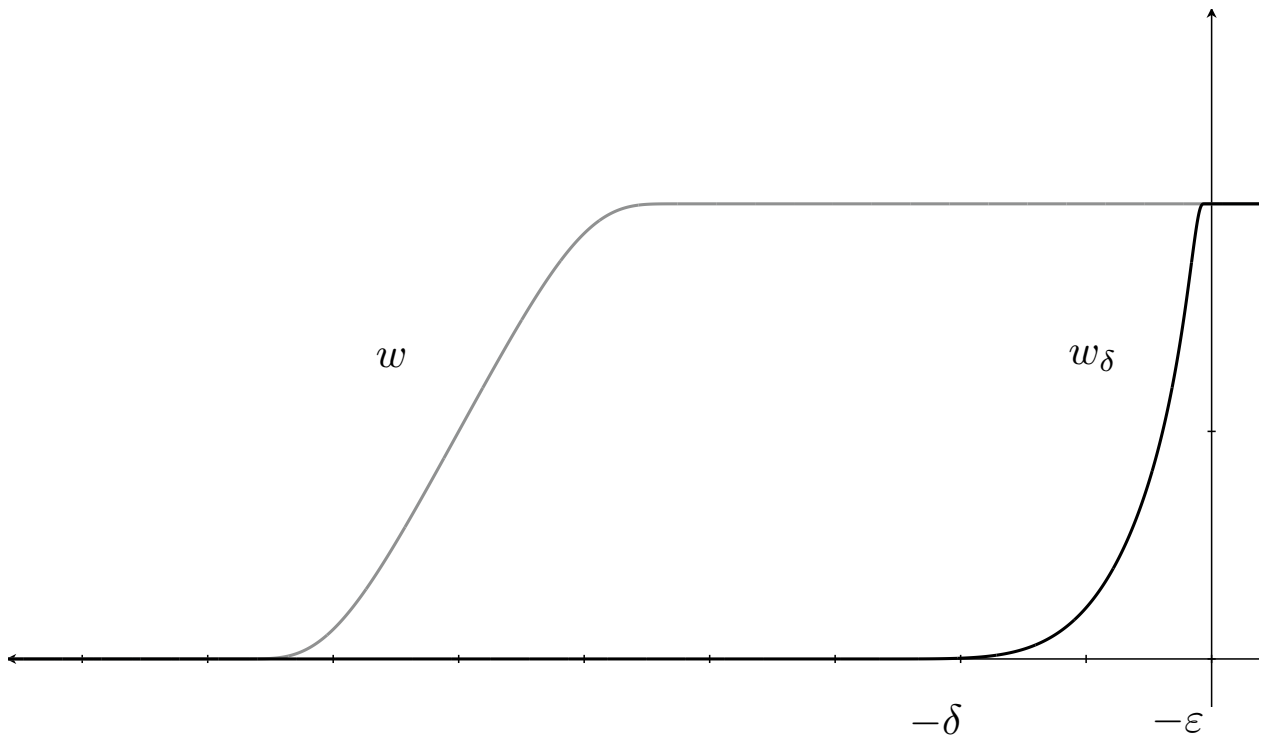
  Such a function can be constructed as follows:
  Let $w\colon\bbR\to[0,1]$ be a fixed function with
  \[w(r)\equiv\begin{cases}
      1&\text{ for } r\geq1\\
      0&\text{ for } r\leq0
  \end{cases}\]
  satisfying $|w'|<10$ and $|w''|<10$.
  Consider $f_\delta(r)=\frac{\delta}{20}\log\frac{-\delta}{r}$ for $r<0$ and $f_\delta(r)=1$ for $r\geq0$. The composition $w_\delta=w\circ f_\delta$ is the desired cutoff function. We have \(f'_\delta(r) = -\tfrac{\delta}{20} \tfrac1r\text{ and }f''_\delta(r) = \frac{\delta}{20}\frac1{r^2}\) for $r<0$, and can estimate
  \begin{align*}
    |r\cdot w'_\delta(r)| &= \left|w'(f_\delta(r))\right| \cdot \left|r\cdot f'_\delta(r)\right| \le 10\cdot r\cdot \frac{\delta}{20}\frac1r <\delta\\
    |r^2\cdot  w''_\delta(r)| &\le |\ddot w(f_\delta(r))|\cdot |r^2\cdot f'_\delta(r)^2| + |w'(f_\delta(r))| \cdot |r^2\cdot f''_\delta(r)|\\
      &\le 10\cdot r^2\cdot\frac{\delta^2}{400} \frac1{r^2} + 10\cdot r^2\cdot \frac{\delta}{20}\frac1{r^2} < \delta
  \end{align*}
  as desired.
  
  By \cref{lem:existence-of-cutoff function}, stated and proved below, there exists a $\delta>0$ such that
  \[
    G_\delta(t,d)\coloneqq \begin{cases}
      G(2t,d) &\text{ if } t\le \frac12\\
      G(1,d)+(2t-1)\cdot w_\delta(r)\cdot \left(\tilde g(d)-G(1,d)\right) &\text{ if }t\ge \frac12
    \end{cases}
  \]
  is Yamabe positive for all $t\in[0,1]$ and $d\in D$.
  Then, $G_{\delta}(d,t)$ is the desired deformation which satisfies the $3$ conditions (i), (ii) and (iii).
  The first two follow immedately from the definition.
  For the third one,  note that if $g(d)=g_\partial(d) + \dr^2$ in a neighborhood of $\partial W$, then $G(t,d)= g_\partial(d) + \dr^2 = g(d)$ in the same neighborhood.
  Thus, we have
  \begin{align*}
    G(1,d)+(2t-1)\cdot w_\delta(r)\cdot \left(\tilde g(d)-G(1,d)\right) = g_\partial(d) + \dr^2
  \end{align*}
  in the same neighborhood, too, implying the third property. 
  Employing \cref{lem:wh-inclusion-criterion} finishes the proof modulo \cref{lem:existence-of-cutoff function}.
\end{proof}

\begin{lemma}\label{lem:existence-of-cutoff function}
  Let $D$ be compact and let $g, g'\colon D\to\calR^{\yamabe>0}_{\two=0}(W)$ be continuous maps such that $\scal_{g(d)}=\scal_{g'(d)}$ on $\partial W$ and the 1-jets $j^1g(d)$ and $j^1g'(d)$ agree on $\partial W$ for all $d\in D$.
  Then, there exists a $\delta>0$ such that 
  \begin{align*}
    G_\delta(t,d) &= g(d) + tw_\delta(r)(g'(d)- g(d))\in \calR^{\yamabe>0}_{\two=0}(W)
  \end{align*}
  for all $d\in D$ and all $t\in[0,1]$.
\end{lemma}

\begin{proof}[Proof of \cref{lem:existence-of-cutoff function}]
For notational clarity, in what follows we write $g=g(d)$ and $G_\delta=G_\delta(d,t)$.
Recall the variational characterization of the principal eigenvalue of the conformal Laplacian
\begin{equation}
  \lambda_1(\mathcal{L}_{G_{\delta}})=\inf_{\phi\neq0\in H^1(W)}\frac{\int_W\left(\frac{4(n-1)}{n-2}|\nabla\phi|^2+\scal_{G_\delta}\phi^2\right)dV}{\int_W\phi^2 dV}.
\end{equation}
To see that $\yamabe([G_\delta])>0$, it suffices to show that $|\scal_{G_\delta}-\scal_g|\to 0$ uniformly in $d$ and $t$. Once we establish this, the bilinear form in the Rayleigh quotient will uniformly converge as $\delta\to0$, because then $|G_\delta- g|\to0$ in the $C^1$-topology, uniformly in $d$ and $t$. Since $\inf_{d\in D}\lambda_1(\mathcal{L}_{g(d)})>0$, this implies that $\inf_{d\in D}\lambda_1(\mathcal{L}_{G_\delta})>0$ for sufficiently small $\delta>0$.
The sign of $\lambda_1(\mathcal{L}_{g})$ agrees with the sign of the Yamabe invariant and $\yamabe([g])>0$ and it follows that $\yamabe([G_\delta])>0$ for all sufficiently small $\delta$.

\medskip

To show that $|\scal_{G_\delta}-\scal_g|\to 0$ as $\delta\to0$ uniformly in $d$, we note that $G_\delta=g$ on $\{|r|\geq\delta\}$.
Here and throughout, we write $\nabla$ for the Levi-Civita connection of $g$.
We restrict to $\delta$ sufficiently small so that there is a $C_1$ independent of $d\in D$ satisfying
\begin{align}\label{eq:g'gest}
  \begin{split}
    &\max_{X\in TW\setminus\{0\}}|X|^2_{G_\delta}/|X|^2_g<2,\quad |g'-g|_g<C_1r^2,\quad |\nabla(g'-g)|<C_1 |r|,\\
    &\qquad\qquad\qquad|\scal_{g'}-\scal_g|<C_1 |r|,\quad |\nabla^2(g'-g)|\leq C_1
  \end{split}
\end{align}
on the region $\{|r|\leq\delta\}$. We proceed by estimating $|\scal_{G_\delta}-\scal_g|$ on $\{|r|\leq\delta\}$.
First note that $G_\delta\to g$ as $\delta\to0$ uniformly in $W$, $d$, and $t$.
By \cite[Proposition 16]{BrendleMarquesNeves}, we have
\begin{equation}\label{eq:scalarcurvaturediffGdelta}
    \scal_{G_\delta}-\scal_g=P_g(tw_\delta(g'-g))+Q_g(tw_\delta(g'-g))
\end{equation}
where 
\begin{align}\label{eq:PQdef}
  \begin{split}
    P_g(h)&=-\Delta_g(\mathrm{Tr}_gh)+\nabla^i\nabla^j h_{ij}-\langle h,\mathrm{Ric}_g\rangle_g,\\
    |Q_g(h)|&\leq C_2\Bigl(|\nabla h|^2q^3+|h|\cdot|\nabla^2 h|q^2+(|h|\cdot|\nabla^2 h|+|\mathrm{Ric}_g|\cdot|h|^2)q\Bigr)
  \end{split}
\end{align}
where $q=\max_{X\in TW\setminus\{0\}}|X|^2_{G_\delta}/|X|^2_g<2$ and $C_2>0$ is independent of $d$.
Using the linearity of $P_g$, we compute
\begin{align}\label{eq:P to P estimate1}
  \begin{split}
    {}&P_{g}(tw_\delta(g'-g))\\ 
    &= tP_{g}(w_\delta(g'-g))\\
    &= t\left(-\Delta_g(w_\delta\mathrm{Tr}_g(g'-g))+\nabla^i\nabla^j(w_\delta(g'-g)_{ij})-w_\delta\langle g'-g,\mathrm{Ric}_g\rangle\right)\\
    &=t\big{(}w_\delta P_g(g'-g)+2w_\delta'\mathrm{div}_g(g'-g)(\partial_r)-2w_\delta'\partial_r\mathrm{Tr}_g(g'-g)+w_\delta''(g'-g)(\partial_r,\partial_r)\\
    &\quad-w_\delta''\mathrm{Tr}_g(g'-g)+w_\delta'\langle\nabla^2r,g'-g\rangle_g-w_\delta'(\Delta_gr)\mathrm{Tr}_g(g'-g)\big{)},
  \end{split}
\end{align}
where we have used the fact that $\nabla^2w_\delta=w_\delta'' dr\otimes dr+w_\delta'\nabla^2r$. Before proceeding, notice that \eqref{eq:g'gest} implies $|\nabla^2 r|\leq C_1|r|$.
Continuing from \eqref{eq:P to P estimate1}, we combine \eqref{eq:g'gest}, the stated properties of $w_\delta$, and the fact that $t\leq1$ to obtain
\begin{align}\label{eq:Pest}
  \begin{split}
    &|P_{g}(tw_\delta(g'-g))-tw_\delta P_g(g'-g)|\\
    &\leq C_3\left( |r|\cdot|w_\delta'|+r^2|w_\delta''|+r^2|w_\delta'|\right)\\
    &\leq{} 3C_3\delta,
  \end{split}
\end{align}
for a $C_3$ independent of $d\in D$.

Turning our attention to $Q_g$, applying $q<2$ to \eqref{eq:PQdef} gives
\begin{align}\label{eq:Qest1}
  \begin{split}
    |Q_g(tw_\delta(g'-g))|\leq{}&8C_2(|\nabla (tw_\delta(g'-g))|^2+|(tw_\delta(g'-g))|\cdot|\nabla^2(tw_\delta(g'-g))|\\
    &\qquad\qquad+|\mathrm{Ric}_g|\cdot|(tw_\delta(g'-g))|^2).
  \end{split}
\end{align}
To estimate the first term of \eqref{eq:Qest1}, we use \eqref{eq:g'gest} and the properties of $w_\delta$ to find
\begin{align}
  |\nabla (tw_\delta(g'-g))|\leq |w_\delta'|\cdot|g'-g|+|\nabla(g'-g)|\leq 2C_1 |r|\leq 2C_1\delta.
\end{align}
For the second term of \eqref{eq:Qest1}, we use the estimates on $w_\delta$:
\begin{align}
  \begin{split}
    |(tw_\delta(g'-g))|\cdot&|\nabla^2(tw_\delta(g'-g))|\\
    \leq{}& t C_1r^2(t|w_\delta''|\cdot|g'-g|+t|w_\delta'|\cdot|\nabla (g'-g)|+tw_\delta|\nabla^2(g'-g)|)\\
    \leq{}&  C_1r^2(|w_\delta''|C_1r^2+|w_\delta'|C_1|r|+ C_1)\\
    \leq{}& C_1r^2(\delta C_1+\delta C_1+C_1)\\
    \leq{}& 3C_1^2\delta.
  \end{split}
\end{align}
The final term of \eqref{eq:Qest1} is bounded by $|g'-g|^2<C_1^2r^4\leq C_1^2\delta$.
Combining the preceding estimates shows there is a $C_4>0$ independent of $d\in D$ so that
\begin{equation}\label{eq:Qestfin1}
  |Q_g(tw_\delta(g'-g))|\leq C_4\delta.
\end{equation}
Performing nearly identical estimates shows
\begin{equation}\label{eq:Qestfin2}
  |Q_g(g'-g)|\leq C_4 \delta.
\end{equation}
We now put together the above estimates. Combining \eqref{eq:Pest}, \eqref{eq:Qestfin1}, \eqref{eq:Qestfin2}, and the scalar curvature estimate in \eqref{eq:g'gest}, there exists a $C$ independent of $d$ such that
\begin{align}
  \begin{split}
    |\scal_{G_\delta}-\scal_g|\leq{}&|\scal_{G_\delta}-\scal_g-tw_\delta(\scal_{g'}-\scal_g)|+|tw_\delta(\scal_{g'}-\scal_g)|\\
    \leq{}&|P_g(tw_\delta(G_\delta-g))-tw_\delta P_g(G_\delta-g)|\\
    &+|Q_g(G_\delta-g)-tw_\delta Q_g(g'-g)|+|tw_\delta(\scal_{g'}-\scal_g)|\\
    ={}& |P_g(tw_\delta(g'-g))-tw_\delta P_g(g'-g)|\\
    {}&+|Q_g(tw_\delta(g'-g))|+|tw_\delta Q_g(g'-g)|+tw_\delta|\scal_{g'}-\scal_g|\\
    \leq{}& 3C_3 \delta + 2 C_4 \delta + C_1 |r| 
  \end{split}
\end{align}
on the region $\{|r|\leq\delta\}$.
We conclude that $\scal_{G_\delta}\to \scal_g$ uniformly as $\delta\to0$ and $G_\delta\to g$ uniformly as $\delta\to0$ uniformly in $d$ and $t$, finishing the proof.
\end{proof}

\section{From Yamabe positive to Positive scalar curvature}\label{sec:from-psc-to-conformal-psc}
In this section we show that the maps (3) and (4) are weak homotopy equivalences.
Recall that these maps are the following inclusions
\[\begin{tikzcd}
  \calR^{\yamabe>0}_{\scal_\partial>0,\two=0}(W)\arrow[r,hook, "(3)"]
    & \calR^{\yamabe>0}_{\yamabe_\partial>0,\two=0}(W)\\[-.5cm]
  \calR^{\psc}_{\yamabe_\partial>0,\two=0}(W)\arrow[r,hook, "(4)"]
    & \calR^{\yamabe>0}_{\yamabe_\partial>0,\two=0}(W)
\end{tikzcd}\]
The proofs in this section rely on the observation that for a given metric $g$ the space of functions $u\colon M\to(0,\infty)$ such that $u^{\frac{4}{n-2}}\cdot g$ has positive scalar curvature is contractible, see \cref{lem:convexity-of-positive-conformal-factors}.
In order to give rigorous proofs, we need the notion of microfibration and a lemma about them.

\begin{definition}
  A map $f\colon E\to B$ is called a \emph{Serre microfibration}, if for every $CW$-complex $X$ and any homotopy $H\colon X\times[0,1]\to B$ and every map $h\colon X\to E$ such that $H(x,0) = f(h(x))$, there exists a neighbourhood $U\subset X\times [0,1]$ of $X\times\{0\}$ and a lift $\tilde H\colon U\to E$, that is $\tilde H(x,0) = h(x)$ and $f\circ \tilde H(x,t) = H(x,t)$ for $(x,t)\in U$.
  Such a homotopy $\tilde H$ is also called a \emph{microlift}.
\end{definition}

The following lemma states that microfibrations with contractible fibers are actually fibrations and thus weak homotopy equivalences.

\begin{lemma}[{\cite[Lemma 2.2]{Weiss_What-does-the-classifying-space-of-a-category-classify}}]\label{lem:weiss-microfibration-is-a-fibration}
  If $f\colon E\to B$ is a Serre microfibration such that $f^{-1}(b)$ is (weakly) contractible for all $b\in B$, then $f$ is a Serre fibration and a weak homotopy equivalence.
\end{lemma}

This lemma has the following consequence, which has also been observed by Raptis in \cite[Example 1.2]{Raptis_On-Serre-microfibrations-and-a-lemma-of-M-Weiss}.

\begin{lemma}\label{prop:open-subset-of-serre-fibration-is-microfibration}
  If $\pi\colon E\to B$ is a Serre fibration and $U\subset E$ is open such that $\pi^{-1}(b)\cap U$ is contractible for all $b\in B$, then $\pi|_{U}\colon U \to B$ is a Serre fibration and a weak homotopy equivalence.
\end{lemma}

\begin{proof}
  Let $h\colon X\times\{0\}\to U$ be a map and $H\colon X\times[0,1]\to B$ be a homotopy such that $H(x,0) = \pi(h(x))$. Since $\pi\colon E\to B$ is a Serre fibration, we have a lift $\tilde H$ in the following diagram:
  \[\begin{tikzcd}
    X\times\{0\} \arrow[r,"h"] \arrow[d] 
      & U \arrow[r, hook] \arrow[d]
        & E \arrow[d, "\pr"] \\
    X\times[0,1] \arrow[r,"H"]\arrow[rru, dashed, "\tilde H"]
      & B \arrow[r, equal]
        & B
  \end{tikzcd}\]
  Since $U\subset E$ is open and contains $\tilde H(X\times\{0\}) = h(X)$, $\tilde H^{-1}(U)$ is a neighbourhood $N$ of $X\times\{0\}$. 
  Therefore, $\tilde H|_{N}\colon N\to U$ is a microlift, $\pi|_{U}$ is a Serre microfibration and thus a Serre fibration and a weak homotopy equivalence by \cref{lem:weiss-microfibration-is-a-fibration}.
\end{proof}

We can now turn to the proof that (3) and (4) are weak equivalences.
The underlying idea in both proofs is to replace the relevant space of Yamabe positive metrics by the weakly equivalent space of pairs $(g,\varphi)$, where $g$ is a metric and $\varphi$ is a conformal factor such that the conformal change of $g$ by some power of $\varphi$ has positive scalar curvature.
This replacement is then shown to be homotopy equivalent to the relevant space of psc metrics by means of an explicit homotopy.
Pertaining to \cref{prop:adjust-normal-vector}, we may assume that $\partial_r$ is the universial unit normal vector field.

\begin{lemma}\label{lem:make-boundary-curvature-positive}
  The inclusion 
  \[
  \begin{tikzcd}
    \calR^{\yamabe>0}_{\scal_\partial>0,\two=0}(W)\arrow[r,hook]&\calR^{\yamabe>0}_{\yamabe_\partial>0,\two=0}(W)
  \end{tikzcd}\]
  is a weak equivalence.
\end{lemma}

\begin{proof}
  We will distinguish between the cases $n=3$ and $n\ge4$, starting with the latter.
  First, we define the following:
  \[
    Z\coloneqq \left\{(g,\varphi)\ \left|\  
      \scal_{\varphi^{\frac{4}{n-3}}g_\partial}>0
    \right.\right\}\subset \calR^{\yamabe>0}_{\yamabe_\partial>0,\two=0}(W)\times C^\infty(\partial W,(0,\infty)),
  \]
  Note that the dimension of the boundary is given by $(n-1)$ which explains the seemingly unusual exponent in the conformal factor.
  We observe that $Z\subset \calR^{\yamabe>0}_{\yamabe_\partial>0,\two=0}(W)\times C^\infty(\partial W,(0,\infty))$ is open because \enquote{$\scal>0$} is an open condition in the $C^\infty$ topology.
  For any metric $g_\partial$, the fiber of the forgetful map $Z\to \calR^{\yamabe>0}_{\yamabe_\partial>0,\two=0}(W)$ over $g$ is convex by \cref{lem:convexity-of-positive-conformal-factors} and hence contractible.
  Since the projection $\calR^{\yamabe>0}_{\yamabe_\partial>0,\two=0}(W)\times C^\infty(\partial W)\to \calR^{\yamabe>0}_{\yamabe_\partial>0,\two=0}(W)$ is a Serre fibration, \cref{prop:open-subset-of-serre-fibration-is-microfibration} implies that $Z\to \calR^{\yamabe>0}_{\yamabe_\partial>0,\two=0}(W)$ is a weak homotopy equivalence.
  Finally, for $\varphi\colon\partial W\to (0,\infty)$, we define $\varphi_W\colon W\to (0,\infty)$ via
  \[x\mapsto \begin{cases}
    1 &\text{ if } x\not\in\im c\\
    \eta(r)\varphi(y)+(1-\eta(r)) &\text{ if } x=c(y,r)
  \end{cases},\]
  where $c\colon \partial W\times(-1,0]\embeds W$ is a fixed collar and $\eta\colon(-1,0]\to[0,1]$ is a fixed function that satisfies $\eta|_{(-1,-1+\eps)} = 0$ and $\eta|_{(-\eps,0]} = 1$ for some $\eps>0$.
  Since $\eta=1$ near $0$, we have $\varphi_W(y,0) = \varphi(y)$ and $\partial_r\varphi_W|_{\partial W\times\{0\}} = 0$.
  We define the following maps 
  \[\begin{tikzcd}
    \calR^{\yamabe>0}_{\scal_\partial>0,\two=0}(W)\arrow[r,"\Psi"] & Z,
      & g \arrow[r,mapsto] &(g,1)\\[-.5cm]
    Z\arrow[r,"\Phi"] &\calR^{\yamabe>0}_{\scal_\partial>0,\two=0}(W),
      & (g,\varphi)\arrow[r,mapsto] &\varphi_W^{\frac4{n-3}}g
  \end{tikzcd}.\]
  Although the exponent $\tfrac4{n-3}$ is the boundary conformal exponent rather than the ambient one, the resulting ambient metric is still conformal to $g$, so its Yamabe positivity is unchanged.
  By construction, the metric induced by $\varphi_W^{\frac4{n-3}}g$ on the boundary is precisely $\varphi^{\frac4{n-3}}g_\partial$, hence it has positive scalar curvature.
  We claim that the respective compositions are homotopic to the identity.
  This is clear for $\Phi\circ\Psi = \id$ and for $\Psi\circ\Phi$ a homotopy from the identity is given by 
  \begin{align*}
    H\colon [0,1]\times Z&\to Z\\
      (t,(g,\varphi))&\mapsto \left((t\varphi_W + 1-t)^{\frac{4}{n-3}}g,\frac{\varphi}{t\varphi + 1-t}\right),
  \end{align*}
  which is well-defined because 
  \[\left(\frac{\varphi}{t\varphi + 1-t}\right)^{\frac{4}{n-3}}(t\varphi_W + 1-t)^{\frac{4}{n-3}}g = (\varphi_W)^{\frac{4}{n-3}}g\]
  induces a psc metric on the boundary by construction.
  Therefore, $\Phi$ and $\Psi$ are homotopy equivalences.
  It follows that the inclusion 
  \[\begin{tikzcd}
      \calR^{\yamabe>0}_{\scal_\partial>0,\two=0}(W)\ar[r,hook] &\calR^{\yamabe>0}_{\yamabe_\partial>0,\two=0}(W)
    \end{tikzcd}
  \]
  is a weak homotopy equivalence, since it factors as the following composition of weak homotopy equivalences:
  \[
    \begin{tikzcd}
    \calR^{\yamabe>0}_{\scal_\partial>0,\two=0}(W)\arrow[r,"\Psi"]
      & Z \arrow[r]
        & \calR^{\yamabe>0}_{\yamabe_\partial>0,\two=0}(W).
    \end{tikzcd}
  \]
  The case $n=3$ is very similar, we replace the definition of $Z$ by the following
  \[
    Z\coloneqq \left\{(g,\varphi)\ \left|\  \begin{matrix}
      \scal_{e^{2\varphi}g_\partial}>0
    \end{matrix}
    \right.\right\}\subset \calR^{\yamabe>0}_{\yamabe_\partial>0,\two=0}(W)\times C^\infty(\partial W),
  \]
  Again, by \cref{lem:convexity-of-positive-conformal-factors}, the fibers of the forgetful map $Z\to \calR^{\yamabe>0}_{\yamabe_\partial>0,\two=0}(W)$ are convex and hence contractible.
  The rest of the argument goes through verbatim with the following obvious adjustments:
  \begin{equation*}
    \Phi(g,\varphi) = e^{2\varphi}g\quad\text{ and }\quad H(t,(g,\varphi))\coloneqq (e^{2t\varphi}g, (1-t)\varphi).\qedhere
  \end{equation*}
\end{proof}

\begin{lemma}\label{lem:make-interior-curvature-positive}
  The inclusion $\calR^{\psc}_{\yamabe_\partial>0,\two=0}(W)\embeds \calR^{\yamabe>0}_{\yamabe_\partial>0,\two=0}(W)$ is a weak homotopy equivalence.
\end{lemma}

\begin{proof}
  We define the auxiliary space
  \[
    Z\coloneqq \left\{(g,\varphi)\ \left|\  
    \begin{matrix}
      \scal_{\varphi^{\frac{4}{n-2}}g}>0\\
      \partial_{\nu}\varphi=0 \text{ along $\partial W$}
    \end{matrix}
    \right.\right\}\subset \calR^{\yamabe>0}_{\yamabe_\partial>0,\two=0}(W)\times C^\infty(W,(0,\infty)),
  \]
  where $\nu_g$ denotes the inward pointing unit normal vector field along $\partial W$.
  We observe that $Z$ is an open subset of 
  \[Z'\coloneqq \{(g,\varphi)\colon g\in\calR^{\yamabe>0}_{\yamabe_\partial>0,\two=0}(W)\text{ and }\partial_{\nu}\varphi=0 \text{ along $\partial W$}\}\]
  \begin{claim*}
    The projection $Z'\to \calR^{\yamabe>0}_{\yamabe_\partial>0,\two=0}(W)$ to the space of all metrics on $W$ is a fibration.
  \end{claim*}
  \begin{proof}[Proof of Claim]
    We start by fixing a collar $\partial W\times(-\eps,0]\subset W$ with collar coordinate $s$ and a reference metric $g_0$.
    Now, given a homotopy lifting diagram
    \[
    \begin{tikzcd}
        A\times\{0\} \arrow[rr,"\tilde h"] \arrow[d] 
          && Z' \arrow[d] \\
        A\times[0,1] \arrow[rr,"H"]\arrow[rru,dashed, "\tilde H"]
          && \calR^{\yamabe>0}_{\yamabe_\partial>0,\two=0}(W)
    \end{tikzcd}
    \]
    we define for $\tilde h(a) = (g_a,u_a)$ a homotopy of functions via
    \[
    u_{a,t} \coloneqq u_{a} - \eta(s)\cdot s \cdot \mathrm{ds}(\nu_{h_{a,t}})^{-1} \partial_{\nu_{h_{a,t}}} u_{a}
    \]
    and we obtain a homotopy $\tilde H$ via $(a,t)\mapsto (u_{a,t},h_{a,t})$.
    Abbreviating $m_{a,t}\coloneqq\mathrm{ds}(\nu_{h_{a,t}})^{-1}$ At $x = (y,0)\in\partial W$, we compute the derivative
    \[\partial_{\nu_{h_{a,t}}} \left(\eta(s)\cdot s \cdot m_{a,t} \partial_{\nu_{h_{a,t}}}u_{a}\right) = \mathrm{ds}(\nu_{h_{a,t}})\cdot m_{a,t} \partial_{\nu_{h_{a,t}}}u_{a} = \partial_{\nu_{h_{a,t}}}u_a,\]
    thus proving $\partial_{\nu_{h_{a,t}}} u_{a,t}=0$.
  \end{proof}
  Since $Z\subset Z'$ is open, the projection $Z\to \calR^{\yamabe>0}_{\yamabe_\partial>0,\two=0}(W)$ is a microfibration.
  By \cref{lem:convexity-of-positive-conformal-factors}, fibers of the forgetful map $Z\to \calR^{\yamabe>0}_{\yamabe_\partial>0,\two=0}(W)$ are contractible and this map is hence a weak homotopy equivalence.
  
  We claim that the following maps are mutually inverse homotopy equivalences:
  \[\begin{tikzcd}
    \calR^{\psc}_{\yamabe_\partial>0,\two=0}(W)\arrow[r,"\Psi"] & Z,
      & g \arrow[r,mapsto] &(g,1)\\[-.5cm]
    Z\arrow[r,"\Phi"] &\calR^{\psc}_{\yamabe_\partial>0,\two=0}(W),
      & (g,\varphi)\arrow[r,mapsto] &\varphi^{\frac4{n-2}}g
  \end{tikzcd}.\]
  A homotopy from $\Psi\circ\Phi$ to the identity on $Z$ is given by
  \[(t,(g,\varphi))\mapsto \left((t\varphi + 1-t)^{\frac{4}{n-2}}g,\ \frac{\varphi}{t\varphi + 1-t}\right).\]
  The inclusion $\calR^{\psc}_{\yamabe_\partial>0,\two=0}(W)\embeds \calR^{\yamabe>0}_{\yamabe_\partial>0,\two=0}(W)$ can be decomposed into the composition 
  \[
  \begin{tikzcd}
    \calR^{\psc}_{\yamabe_\partial>0,\two=0}(W)\ar[r,hook] & Z \ar[r] & \calR^{\yamabe>0}_{\yamabe_\partial>0,\two=0}(W)
  \end{tikzcd}
  \] of two weak homotopy equivalences and is thus a weak homotopy equivalence itself.
\end{proof}

\begin{remark}
  The assignment $g\mapsto (g,v_g)$ for $v_g$ the normalized, positive principal eigenfunction with Neumann boundary condition for the conformal Laplacian is a concrete homotopy inverse to the projection $Z\to \calR^{\yamabe>0}_{\yamabe_\partial>0,\two=0}(W)$, see \cite[Proof of Theorem A (1)]{Antonelli-Frenck-Hanke_spaces-of-metrics-with-positive-spectral-scalar-curvature}.
\end{remark}

In order to state a corollary of this in the case where $W$ is closed, let 
\[\calC^{\psc}(W)\coloneqq \faktor{\calR^{\yamabe>0}(W)}{C^\infty(W,(0,\infty))}\]
denote space of conformal classes of Riemannian metrics containing a representative of positive scalar curvature. 

\begin{cor}\label{cor:projection-onto-positive-conformal-classes-is-a-whe}
  The projection $\calR^{\psc}(W)\to \calC^{\psc}(W)$ onto the quotient space of positive conformal classes is a weak homotopy equivalence.
\end{cor}

\begin{proof}
  We start by noting that the action 
  \[C^\infty(W,(0,\infty))\actson \calR^{\yamabe>0}(W)\]
  is free and admits a global slice function, which can be defined as follows:
  Fix a positive smooth density $\mu$ on $W$ and define
  \[s(g)\coloneqq \left(\frac{dV_g}{\mu}\right)^{-2/n}\cdot g.\]
  A quick calculation gives that $s(g) = s(u^{4/(n-2)}g)$ for every positive function $u$.
  Thus, $s\colon \calC^{\psc}(W)\to \calR^{\yamabe>0}(W)$ defines a slice function.
  Therefore, the quotient map 
  \[\calR^{\yamabe>0}(W)\too \faktor{\calR^{\yamabe>0}(W)}{C^\infty(W,(0,\infty))} \]
  is a fibration and the quotient of this action is given by $\calC^{\psc}(W)$.
  Thus, the projection $\calR^{\yamabe>0}(W)\to \calC^{\psc}(W)$ is a fibration with contractible fibers given by $C^\infty(W,(0,\infty))$ and is hence a weak homotopy equivalence.
  The projection $\calR^{\psc}(W)\to \calC^{\psc}(W)$ from \cref{cor:projection-onto-positive-conformal-classes-is-a-whe} then is given by the following composition of weak homotopy equivalences:
  \[
    \calR^{\psc}(W)\embeds \calR^{\yamabe>0}(W)\to \calC^{\psc}(W).\qedhere
  \]
\end{proof}

\cref{lem:make-interior-curvature-positive} recovers \cite[Theorem 7.1]{Akutagawa-Botvinnik_The-relative-Yamabe-invariant}.
We note that the use of \cref{lem:weiss-microfibration-is-a-fibration} fixes an inaccuracy in Akutagawa--Botvinnik's proof, see \cite[Lemma A.2]{WangZhu} for a conceptually different fix due to Akutagawa--Botvinnik.

\section{Applications}\label{sec:main-proofs}
\begin{proof}[Proof of \cref{main:cor-3-disk}]
  Let us assume that $\calR^{\psc}_{\two=0}(W)$ is non empty. 
  By the Uniformization theorem, any metric on the $2$-sphere is Yamabe-positive, so we have an equality $\calR^{\psc}_{\two=0}(W) = \calR^{\psc}_{\two=0,Y_\partial>0}(W)$.
  Hence, the inclusion $\iota\colon\calR^{\psc}_\product(W)\embeds \calR^{\psc}_{\two=0}(W) = \calR^{\psc}_{\two=0,Y_\partial>0}(W)$ is a weak homotopy equivalence by \cref{thm:main}. 
  Now, the restriction map $p\colon \calR^{\psc}_\product(W)\to \calR^{\psc}(\partial W)$ is a fibration \cite[Theorem 1.1]{Ebert-Frenck_The-GromovLawsonChernysh-surgery-theorem}\footnote{Formally speaking, this requires a preliminary step of adjusting the metrics using \cref{prop:adjust-normal-vector} before applying \cite[Theorem 1.1]{Ebert-Frenck_The-GromovLawsonChernysh-surgery-theorem}.}. By \cite[3.4]{Rosenberg-Stolz_Metrics-of-positive-scalar-curvature-and-connections-with-surgery}, the space $\calR^{\psc}(S^2)$ is contractible and hence so is $\calR^{\psc}(\partial W) = \calR^{\psc}(S^2\amalg\dots\amalg S^2) \cong \calR^{\psc}(S^2)\times\dots\times \calR^{\psc}(S^2)$. 
  We thus get a long exact sequence
  \[\begin{tikzcd}
    \pi_{k+1}\left(\calR^{\psc}_{\product,g_\partial = g_\circ}(W)\right) \arrow[r]
        & \pi_{k+1}\left(\calR^{\psc}_{\product}(W)\right) \arrow[r]
            \arrow[d, phantom, ""{coordinate, name=Z}]
          &  \pi_{k+1}\left(\calR^{\psc}(\partial W)\right) \arrow[dll,
              "{\partial}",
              swap,
              rounded corners,
              to path={ -- ([xshift=2ex]\tikztostart.east)
              |- (Z) [near end]\tikztonodes
              -| ([xshift=-2ex]\tikztotarget.west)
              -- (\tikztotarget)}] \\
        \pi_k\left(\calR^{\psc}_{\product,g_\partial = g_\circ}(W)\right) \arrow[r]
          & \pi_k\left(\calR^{\psc}_{\product}(W)\right) \arrow[r]
            & \pi_k\left(\calR^{\psc}(\partial W)\right) 
  \end{tikzcd}\]
  where $\calR^{\psc}_{\product,g_\partial = g_\circ}(W)$ denotes the space of psc metrics that restrict to the round metric on each component of $\partial W$.
  We thus observe that the inclusion $\calR^{\psc}_{\product,g_\partial = g_\circ}(W) \embeds \calR^{\psc}_{\product}(W)$ is also a weak homotopy equivalence.
  Next, we note that there is a homeomorphism 
  \[
  \begin{tikzcd}
    \calR^{\psc}_{\product,g_\partial = g_\circ}(W)\arrow[r,"\cong"]&\calR_{\tor}^{\psc}(W\cup_{\partial W}(D^3\amalg \dots\amalg D^3)),
  \end{tikzcd}
  \]
  where the latter space is obtained by closing $W$ up by $3$-disks and requiring that the metric on a neighborhood of each of these $3$-disks is the \emph{torpedo metric} (see \cite[Definition 2.9]{Ebert-Frenck_The-GromovLawsonChernysh-surgery-theorem}).
  The inclusion $\calR_{\tor}^{\psc}(W\cup_{\partial W}(D^3\amalg \dots\amalg D^3))\embeds \calR^{\psc}(W\cup_{\partial W}(D^3\amalg \dots\amalg D^3))$ into the space of all psc metrics on $W\cup_{\partial W}(D^3\amalg \dots\amalg D^3)$ is a weak equivalence by the parametrised version of the famous Gromov--Lawson surgery theorem, see \cite[Theorem 1.1]{Chernysh_On-the-homotopy-type-of-the-space-mathcalRM} or \cite[Theorem 1.2]{Ebert-Frenck_The-GromovLawsonChernysh-surgery-theorem}.
  The proof is completed by the an application of \cite[Theorem 1.2]{Bamler-Kleiner_Ricci-flow-and-contractibility-of-spaces-of-metrics}, which states that the space of psc metrics on a closed $3$-manifold is either empty or contractible.
\end{proof}

\begin{proof}[Proof of \cref{main:cor-4d}]
  By \cref{thm:main}, the inclusion $\calR^{\psc}_{\product}(M\setminus B)\embeds \calR^{\psc}_{\two=0,Y_\partial>0}(M\setminus B)$ is a weak homotopy equivalence.
  The restriction map $\calR^{\psc}_{\product}(M\setminus B)\to \calR^{\psc}(S^3)$ is a fibration by \cite[Theorem 1.1]{Ebert-Frenck_The-GromovLawsonChernysh-surgery-theorem}.
  Since $\calR^{\psc}(S^3)$ is contractible by \cite[Theorem 1.2]{Bamler-Kleiner_Ricci-flow-and-contractibility-of-spaces-of-metrics}, the inclusion of any fiber into $\calR^{\psc}_{\product}(M\setminus B)$ is a weak homotopy equivalence.
  The fiber over the round metric is given by the space $\calR^{\psc}_{\product,g_\partial=g_\circ}(M\setminus B)$ of psc metrics which are of product form near the boundary and induce the round metric on the boundary.
  This space in turn is weakly equivalent to the space of psc metrics on $M$ and the equivalence is given by gluing in a torpedo metric, see \cite[Theorem 1.1]{Chernysh_On-the-homotopy-type-of-the-space-mathcalRM} or \cite[Theorem 1.2]{Ebert-Frenck_The-GromovLawsonChernysh-surgery-theorem}.
  We therefore obtain a zig-zag of weak homotopy equivalences
  \[\calR^{\psc}_{\two=0,Y_\partial>0}(M\setminus B)\xhookleftarrow[\qquad]{\simeq} \calR^{\psc}_{\product}(M\setminus B)\xhookleftarrow[\qquad]{\simeq}\calR^{\psc}_{\product,g_\partial=g_\circ}(M\setminus B) \xhookrightarrow[\qquad]{\simeq} \calR^{\psc}(M)\]
  Finally, since all spaces involved are dominated by CW complexes, weak homotopy equivalences are actually homotopy equivalences and we can invert the arrows pointing in the wrong direction up to homotopy.

  The statement about non connectedness follows from the non connectedness of $\calR^{\psc}\left((S^2\times S^2)^{\#n}\#M\right)$ proven in \cite[Theorem 1.11 and Lemma 2.41]{Konno-Lin_Homological-instability-for-moduli-spaces-of-smooth-4manifolds}
\end{proof}

Before continuing to the proof of \cref{main:cor-k3}, we prove the following statement which shows that the map which doubles psc metrics with product boundary on $D^n$ to psc metrics on $S^n$ generally fails to be a weak equivalence, as mentioned in the introduction.

\begin{prop}\label{prop:doublediff}
    If $h\in \calR^+_{\product}(D^n)$, then $h\cup h^{op}$ is psc-concordant to the round metric $g_\circ$ on $S^n$. In particular, $\rm{inddiff}_{g_\circ}(h\cup h^{op})=0$.
\end{prop}
\begin{proof}
Consider $D^n\times[0,1]$, equipped with the product metric $h+dt^2$.
Round out the edges of this manifold with corners using a curve of positive curvature in the $(r,t)$-rectangle, where $r$ is the collar coordinate of $(D^n,h)$, to produce a manifold with smooth boundary $(M^{n+1},\bar h)$.
Notice that $(M^{n+1},\bar h)$ has positive scalar curvature, nonnegative outward mean curvature, and that $M^{n+1}$ is an $(n+1)$-dimensional disc.
Moreover, the boundary $(\partial M^{n+1},\bar h|_{\partial M})$ is isometric to the double of $h$ with an extra cylinder region added to the middle via a diffeomorphism that equals the identity away from the product region in the double and which parametrizes the cylinder coordinate.
As such, $(\partial M^{n+1},\bar h|_{\partial M})$ is isotopic through metrics of positive scalar curvature to $h\cup h^{op}$.
Now perform the Gromov-Lawson construction to $\bar h$ near an interior point to introduce a region isometric to a torpedo metric, and after removing a cap, we obtain a psc metric $H$ on the cylinder $S^n\times [0,1]$ with the following properties:
\begin{enumerate}
  \item $H$ induces $h\cup h^{op}$ and $g_\circ$ on the boundary components.
  \item $H$ has positive mean curvature on the incoming boundary.
  \item $H$ is of product form near the outgoing boundary.
\end{enumerate}
Applying \cite[Corollary 4.9]{Bar-Hanke_Boundary-conditions-for-scalar-curvature} to deform the mean convex boundary to a product metric produces the desired concordance.
\end{proof}

\begin{proof}[Proof of \cref{main:cor-k3}]
  First, we note that $K$ has a perfect Morse function, that is $K$ consists of one $0$-handle, twenty-two $2$-handles and one $4$-handle.
  Thus, $K\setminus B$ is obtained from $D^4$ by attaching only $2$-handles.
  By \cite{Lawson-Michelsohn_Embedding-and-surrounding-with-positive-mean-curvature}, $K\setminus B$ admits a psc metric with strictly mean convex boundary.
  An application of \cite[Corollary 4.3]{Bar-Hanke_Boundary-conditions-for-scalar-curvature} gives $\calR^{\psc}_{\two=0}(K\setminus B)\not=\emptyset$.

  \medskip

  On the other hand, if $\calR^{\psc}_{\two=0,\yamabe_\partial>0}(K\setminus B)\not=\emptyset$, then $K$ would also admit a psc metric by \cref{main:cor-4d}, which is a contradiction to the fact that $K$ is spin and the $\ahat$-genus of $K$ is non zero.
\end{proof}

\noindent Finally, let us list a few results non triviality of homotopy groups of $\calR^{\psc}_{\two=0,\yamabe_\partial>0}(W)$ for certain compact manifolds $W$.

\begin{theorem}\label{thm:non-trivial-homotopy-groups}
  \begin{enumerate}
    \item Let $W$ be a compact, oriented, totally nonspin manifold of dimension $\dim W=n\ge8$ that admits a psc metric with product boundary.
    Assume that $\partial W$ is $\Spin\times B\pi_1(\partial W)$ nullcobordant.
    Then, there is a surjection $\pi_0(\calR_{\two=0,\yamabe_\partial>0}^{\psc}(W))\twoheadrightarrow\ko^{-n}(\pt)$.
    If $n\equiv0,1(8)$, then $\pi_1(\calR_{\two=0,\yamabe_\partial>0}^{\psc}(W))$ admits a surjection to $\ko^{-n-1}(\pt)\cong\bbZ/2$.
    \item Let $M$ be the product of a compact, connected spin manifold $W$ with boundary that has infinite $K$-area\footnote{An example of such a manifold is given by the $3$-torus with a solid torus removed, see \cite[Example 2.17]{Bar-Hanke_Boundary-conditions-for-scalar-curvature}} and a closed, simply connected spin manifold $F$ that has some non trivial rational Pontryagin class and admits a metric of positive scalar curvature.
    Then, $\pi_k(\calR_{\two=0,\yamabe_\partial>0}^{\psc}(M))$ contains an element of infinite order, provided $\dim(F)\ge5$, $\dim(F)+k\equiv3(4)$ and $0\le k\leq \min(\tfrac{\dim(F)-4}{3},\tfrac{\dim(F)-7}{2})$.
  \end{enumerate}
\end{theorem}
\begin{proof}
  \begin{enumerate}
    \item This follows directly from \cite[Theorem A]{Frenck_Spaces-of-positive-scalar-curvature-metrics-on-totally-nonspin-manifolds-with-spin-boundary} which is the same statement for $\calR^{\psc}_{\product}(W)$. An application of \cref{thm:main} gives  $\calR^{\psc}_{\product}(W)\simeq\calR^{\psc}_{\two=0,\yamabe_\partial >0}(W)$, finishing the proof.
    \item In order to prove this, we employ the construction from the proof of \cite[Theorem 4.13]{Bar-Hanke_Boundary-conditions-for-scalar-curvature}, where we use \cite[Proposition 4.1]{Frenck_Characteristic-numbers-of-manifold-bundles-over-spheres-and-positive-curvature-via-block-bundles-with-an-appendix-by-Georg-Frenck-and-Jens-Reinhold} instead of \cite[Proposition 1.4]{Hanke-Schick-Steimle_The-space-of-metrics-of-positive-scalar-curvature} or \cite[Theorem]{Krannich-Kupers-RandalWilliams_An-mathrmHP2bundle-over-mathrmS4-with-nontrivial-hatAgenus}, which improves the range for $k$.  
  \end{enumerate}
\end{proof}

\appendix
\section{PSC metrics in a conformal class are convex}
\noindent Let $(W,g)$ be a Riemannian manifold of dimension $n\ge2$ with possibly non-empty boundary.
In the case that $\partial W=\emptyset$, the following observation was made by Akutagawa--Botvinnik.
The proof of the general case is virtually identical, but for the sake of completeness we include it.

\begin{lemma}[{\cite[Lemma 7.3]{Akutagawa-Botvinnik_The-relative-Yamabe-invariant}}]\label{lem:convexity-of-positive-conformal-factors}\leavevmode
    Let $W$ be a Riemannian manifold of dimension $n\ge2$ with possibly non-empty boundary and let $g$ be a Riemannian metric on $W$.
    Let $\nu$  denote the outward pointing unit normal vector field of the boundary $\partial W\subset W$.
    \begin{enumerate} 
        \item If $n\ge3$, then the set
        \[\left\{u\in C^\infty(W,(0,\infty))\colon \partial_\nu u=0\text{ and } \scal( u^{\frac{4}{n-2}}\cdot g)>0 \right\}\]
        is convex.
        \item If $n=2$, then the set
        \[\left\{u\in C^\infty(W,(0,\infty))\colon \partial_\nu u=0\text{ and }  \scal(e^{2 u}\cdot g)>0 \right\}\]
        is convex.
    \end{enumerate}
\end{lemma}
\begin{proof}
    If $g$ is not conformal to a metric of positive scalar curvature, then the sets in question are empty and hence convex.
    Therefore, we may in both cases assume that the respective sets are non-empty.
    Furthermore, the condition $\partial_\nu u=0$ is obviously preserved under convex combinations and it thus suffices to verify the scalar curvature estimate in both cases
    \begin{enumerate}
        \item[\textit{(i)}] Let $u_0,u_1\in C^\infty(W,(0,\infty))$ such that $\scal(u_i^{\frac{4}{n-2}}\cdot g)>0$ for $i=0,1$.
        For $t\in[0,1]$ set $u_t\coloneqq (1-t)u_0+tu_1$.
        Then, the scalar curvature of the metric $g_t\coloneqq u_t^{\frac{4}{n-2}}\cdot g$ is given by
        \begin{align}
            \begin{split}
                \scal(g_t) &= u_t^{-\frac{n+2}{n-2}}\Bigl[-\frac{4(n-1)}{n-2}\Delta_g u_t + \scal(g)u_t\Bigr]\\
                &= u_t^{-\frac{n+2}{n-2}}\Bigl[(1-t)\left(-\frac{4(n-1)}{n-2}\Delta_g u_0 + \scal(g)u_0\right)\\
                    &\qquad\qquad\qquad+ t\left(-\frac{4(n-1)}{n-2}\Delta_g u_1 + \scal(g)u_1\right)\Bigr]\\
                &= u_t^{-\frac{n+2}{n-2}}\left[(1-t)u_0^{\frac{n+2}{n-2}}\scal(g_0) + tu_1^{\frac{n+2}{n-2}}\scal(g_1)\right]>0
            \end{split}
        \end{align}
        \item[\textit{(ii)}] The case $d=2$ is similar and follows from the following computation.
        \begin{align*}
            \scal(g_t) &= e^{-2 u_t}\left(\scal(g) - 2\Delta u_t\right)\\
            &= e^{-2 u_t}\left((1-t)(\scal(g) - 2\Delta u_0) + t(\scal(g) - 2\Delta u_1)\right)\\
            &= e^{-2 u_t}\left((1-t)e^{2 u_0}\scal(g_0) + t e^{2 u_1}\scal(g_1)\right)>0.\qedhere
        \end{align*}
    \end{enumerate}
\end{proof}

\noindent We also need the following criterion for inclusions to be weak homotopy equivalences.
\begin{lemma}[{\cite[Proposition 3.24]{Ebert-Frenck_The-GromovLawsonChernysh-surgery-theorem}}]\label{lem:wh-inclusion-criterion}
  Let $f\colon X\to Y$ be the inclusion of a subspace. Then, the following are equivalent:
  \begin{enumerate}
    \item $f$ is a weak homotopy equivalence.
    \item For every $n\ge0$ and every map $G_0\colon D^n\to Y$ such that $G_0(S^{n-1})\subset X$ there exists a homotopy $G\colon [0,1]\times D^n\to Y$ such that $G(0,\_) = G_0$, $G_1(d)\coloneqq G(1,d)\in X$ and $G(s,d)\in X$ if $d\in S^{n-1}$.
  \end{enumerate}
\end{lemma}

  \bigskip
  \printbibliography

@article{Akutagawa-Botvinnik_The-relative-Yamabe-invariant,
 author = {Akutagawa, Kazuo and Botvinnik, Boris},
 title = {The relative {Yamabe} invariant},
 fjournal = {Communications in Analysis and Geometry},
 journal = {Commun. Anal. Geom.},
 issn = {1019-8385},
 volume = {10},
 number = {5},
 pages = {935--969},
 year = {2002},
 language = {English},
 doi = {10.4310/CAG.2002.v10.n5.a2},
 zbMATH = {1925893},
 Zbl = {1034.58007}
}

@article{Akutagawa-Botvinnik_Manifolds-of-positive-scalar-curvature-and-conformal-cobordism-theory,
 author = {Akutagawa, K. and Botvinnik, B.},
 title = {Manifolds of positive scalar curvature and conformal cobordism theory},
 fjournal = {Mathematische Annalen},
 journal = {Math. Ann.},
 issn = {0025-5831},
 volume = {324},
 number = {4},
 pages = {817--840},
 year = {2002},
 language = {English},
 doi = {10.1007/s00208-002-0364-y},
 zbMATH = {1889188},
 Zbl = {1029.53040}
}

@article {AmmannDahlHumbert,
    AUTHOR = {Ammann, Bernd and Dahl, Mattias and Humbert, Emmanuel},
     TITLE = {Harmonic spinors and local deformations of the metric},
   JOURNAL = {Math. Res. Lett.},
  FJOURNAL = {Mathematical Research Letters},
    VOLUME = {18},
      YEAR = {2011},
    NUMBER = {5},
     PAGES = {927--936},
      ISSN = {1073-2780},
   MRCLASS = {58J20 (53C27)},
  MRNUMBER = {2875865},
MRREVIEWER = {Yuri\ A.\ Kordyukov},
       DOI = {10.4310/MRL.2011.v18.n5.a10},
       URL = {https://doi-org.proxy2.cl.msu.edu/10.4310/MRL.2011.v18.n5.a10},
}

@article{berw,
 author = {Botvinnik, Boris and Ebert, Johannes and Randal-Williams, Oscar},
 title = {Infinite loop spaces and positive scalar curvature},
 fjournal = {Inventiones Mathematicae},
 journal = {Invent. Math.},
 issn = {0020-9910},
 volume = {209},
 number = {3},
 pages = {749--835},
 year = {2017},
 language = {English},
 doi = {10.1007/s00222-017-0719-3},
 zbMATH = {6786971},
 Zbl = {1377.53067}
}

@incollection{Bar-Hanke_Boundary-conditions-for-scalar-curvature,
 author = {B{\"a}r, Christian and Hanke, Bernhard},
 title = {Boundary conditions for scalar curvature},
 booktitle = {Perspectives in scalar curvature. Vol. 2},
 isbn = {978-981-12-4999-0; 978-981-12-4935-8; 978-981-12-4937-2},
 pages = {325--377},
 year = {2023},
 publisher = {Singapore: World Scientific},
 language = {English},
 doi = {10.1142/9789811273230_0010},
 zbMATH = {7733276},
 Zbl = {1530.53054}
}

@misc{Bamler-Kleiner_Ricci-flow-and-contractibility-of-spaces-of-metrics,
 author = {Bamler, Richard H. and Kleiner, Bruce},
 title = {Ricci flow and contractibility of spaces of metrics},
 year = {2019},
 howpublished = {Preprint, {arXiv}:1909.08710 [math.{DG}] (2019)},
 url = {https://arxiv.org/abs/1909.08710},
 arXiv = {arXiv:1909.08710}
}

@article{Ebert-Frenck_The-GromovLawsonChernysh-surgery-theorem,
 author = {Ebert, Johannes and Frenck, Georg},
 title = {The {Gromov}-{Lawson}-{Chernysh} surgery theorem},
 fjournal = {Bolet{\'{\i}}n de la Sociedad Matem{\'a}tica Mexicana. Third Series},
 journal = {Bol. Soc. Mat. Mex., III. Ser.},
 issn = {1405-213X},
 volume = {27},
 number = {2},
 pages = {43},
 note = {Id/No 37},
 year = {2021},
 language = {English},
 doi = {10.1007/s40590-021-00310-w},
 zbMATH = {7342844},
 Zbl = {1467.53044}
}

@misc{Chernysh_On-the-homotopy-type-of-the-space-mathcalRM,
 author = {Chernysh, Vladislav},
 title = {On the homotopy type of the space $\mathcal{R}^+({M})$},
 year = {2004},
 howpublished = {Preprint, {arXiv}:math/0405235 [math.{GT}] (2004)},
 url = {https://arxiv.org/abs/math/0405235},
 arXiv = {arXiv:math/0405235}
}

@article{Frenck_Spaces-of-positive-scalar-curvature-metrics-on-totally-nonspin-manifolds-with-spin-boundary,
 author = {Frenck, Georg},
 title = {Spaces of positive scalar curvature metrics on totally nonspin manifolds with spin boundary},
 fjournal = {Mathematische Zeitschrift},
 journal = {Math. Z.},
 issn = {0025-5874},
 volume = {304},
 number = {1},
 pages = {14},
 note = {Id/No 15},
 year = {2023},
 language = {English},
 doi = {10.1007/s00209-023-03270-1},
 zbMATH = {7680046},
 Zbl = {1519.53033}
}

@book {GilbargTru,
 author = {Gilbarg, David and Trudinger, Neil S.},
 title = {Elliptic partial differential equations of second order},
 edition = {Reprint of the 1998 ed.},
 fseries = {Classics in Mathematics},
 series = {Class. Math.},
 issn = {1431-0821},
 isbn = {3-540-41160-7},
 year = {2001},
 publisher = {Berlin: Springer},
 language = {English},
 zbMATH = {1554166},
 Zbl = {1042.35002}
}

@misc{Konno-Lin_Homological-instability-for-moduli-spaces-of-smooth-4manifolds,
 author = {Konno, Hokuto and Lin, Jianfeng},
 title = {Homological instability for moduli spaces of smooth 4-manifolds},
 year = {2022},
 howpublished = {Preprint, {arXiv}:2211.03043 [math.{GT}] (2022)},
 url = {https://arxiv.org/abs/2211.03043},
 arXiv = {arXiv:2211.03043}
}

@misc{WangZhu,
  title={Quadratic Scalar Curvature Decay and Uniform Positivity in Dimensions Four through Seven}, 
  author={Zhehui Wang and Jintian Zhu},
  year={2026},
  eprint={2609.03676},
  archivePrefix={arXiv},
  primaryClass={math.DG},
  url={https://arxiv.org/abs/2609.03676}, 
}

@article{BrendleMarquesNeves,
 author = {Brendle, Simon and Marques, Fernando C. and Neves, Andre},
 title = {Deformations of the hemisphere that increase scalar curvature},
 fjournal = {Inventiones Mathematicae},
 journal = {Invent. Math.},
 issn = {0020-9910},
 volume = {185},
 number = {1},
 pages = {175--197},
 year = {2011},
 language = {English},
 doi = {10.1007/s00222-010-0305-4},
 zbMATH = {5942073},
 Zbl = {1227.53048}
}

@article{Raptis_On-Serre-microfibrations-and-a-lemma-of-M-Weiss,
 author = {Raptis, George},
 title = {On {Serre} microfibrations and a lemma of {M}. {Weiss}},
 fjournal = {Glasgow Mathematical Journal},
 journal = {Glasg. Math. J.},
 issn = {0017-0895},
 volume = {59},
 number = {3},
 pages = {649--657},
 year = {2017},
 language = {English},
 doi = {10.1017/S0017089516000458},
 zbMATH = {6791284},
 Zbl = {1392.55015}
}

@article{Lawson-Michelsohn_Embedding-and-surrounding-with-positive-mean-curvature,
 author = {Lawson, H. Blaine jun. and Michelsohn, Marie-Louise},
 title = {Embedding and surrounding with positive mean curvature},
 fjournal = {Inventiones Mathematicae},
 journal = {Invent. Math.},
 issn = {0020-9910},
 volume = {77},
 pages = {399--419},
 year = {1984},
 language = {English},
 doi = {10.1007/BF01388830},
 url = {https://eudml.org/doc/143152},
 zbMATH = {3884911},
 Zbl = {0555.53027}
}

@incollection{Rosenberg-Stolz_Metrics-of-positive-scalar-curvature-and-connections-with-surgery,
 author = {Rosenberg, Jonathan and Stolz, Stephan},
 title = {Metrics of positive scalar curvature and connections with surgery},
 booktitle = {Surveys on surgery theory. Vol. 2: Papers dedicated to C. T. C. Wall on the occasion of his 60th birthday},
 isbn = {0-691-08815-2; 0-691-08814-4},
 pages = {353--386},
 year = {2001},
 publisher = {Princeton, NJ: Princeton University Press},
 language = {English},
 zbMATH = {1588236},
 Zbl = {0971.57003}
}

@article{Weiss_What-does-the-classifying-space-of-a-category-classify,
 author = {Weiss, Michael},
 title = {What does the classifying space of a category classify?},
 fjournal = {Homology, Homotopy and Applications},
 journal = {Homology Homotopy Appl.},
 issn = {1532-0073},
 volume = {7},
 number = {1},
 pages = {185--195},
 year = {2005},
 language = {English},
 doi = {10.4310/HHA.2005.v7.n1.a10},
 url = {intlpress.com/hha/v7/n1/},
 zbMATH = {2235619},
 Zbl = {1093.57012}
}

@article{Kobayashi_Scalar-curvature-of-a-metric-with-unit-volume,
 author = {Kobayashi, Osamu},
 title = {Scalar curvature of a metric with unit volume},
 fjournal = {Mathematische Annalen},
 journal = {Math. Ann.},
 issn = {0025-5831},
 volume = {279},
 number = {1-2},
 pages = {253--265},
 year = {1987},
 language = {English},
 doi = {10.1007/BF01461722},
 url = {https://eudml.org/doc/164321},
 zbMATH = {3988173},
 Zbl = {0611.53037}
}

@article{Hanke-Schick-Steimle_The-space-of-metrics-of-positive-scalar-curvature,
 author = {Hanke, Bernhard and Schick, Thomas and Steimle, Wolfgang},
 title = {The space of metrics of positive scalar curvature},
 fjournal = {Publications Math{\'e}matiques},
 journal = {Publ. Math., Inst. Hautes {\'E}tud. Sci.},
 issn = {0073-8301},
 volume = {120},
 pages = {335--367},
 year = {2014},
 language = {English},
 doi = {10.1007/s10240-014-0062-9},
 zbMATH = {6381123},
 Zbl = {1321.58008}
}

@article{Krannich-Kupers-RandalWilliams_An-mathrmHP2bundle-over-mathrmS4-with-nontrivial-hatAgenus,
 author = {Krannich, Manuel and Kupers, Alexander and Randal-Williams, Oscar},
 title = {An {{\(\mathrm{HP}^2\)}}-bundle over {{\(\mathrm{S}^4\)}} with nontrivial {{\(\hat{A}\)}}-genus},
 fjournal = {Comptes Rendus. Math{\'e}matique. Acad{\'e}mie des Sciences, Paris},
 journal = {C. R., Math., Acad. Sci. Paris},
 issn = {1631-073X},
 volume = {359},
 number = {2},
 pages = {149--154},
 year = {2021},
 language = {English},
 doi = {10.5802/crmath.156},
 zbMATH = {7326183},
 Zbl = {1461.57015}
}

@article{Frenck_Characteristic-numbers-of-manifold-bundles-over-spheres-and-positive-curvature-via-block-bundles-with-an-appendix-by-Georg-Frenck-and-Jens-Reinhold,
 author = {Frenck, Georg},
 title = {Characteristic numbers of manifold bundles over spheres and positive curvature via block bundles (with an appendix by {Georg} {Frenck} and {Jens} {Reinhold})},
 fjournal = {Forum of Mathematics, Sigma},
 journal = {Forum Math. Sigma},
 issn = {2050-5094},
 volume = {13},
 pages = {34},
 note = {Id/No e138},
 year = {2025},
 language = {English},
 doi = {10.1017/fms.2025.10054},
 zbMATH = {8091228}
}

@article{Carlotto-Li_Constrained-deformations-of-positive-scalar-curvature-metrics-II,
 author = {Carlotto, Alessandro and Li, Chao},
 title = {Constrained deformations of positive scalar curvature metrics. {II}},
 fjournal = {Communications on Pure and Applied Mathematics},
 journal = {Commun. Pure Appl. Math.},
 issn = {0010-3640},
 volume = {77},
 number = {1},
 pages = {795--862},
 year = {2024},
 language = {English},
 doi = {10.1002/cpa.22153},
 zbMATH = {7782039},
 Zbl = {1533.83008}
}

@misc{Antonelli-Frenck-Hanke_spaces-of-metrics-with-positive-spectral-scalar-curvature,
      title={Spaces of metrics with positive spectral scalar curvature}, 
      author={Gioacchino Antonelli and Georg Frenck and Bernhard Hanke},
      year={2026},
      eprint={2607.28467},
      archivePrefix={arXiv},
      primaryClass={math.DG},
      url={https://arxiv.org/abs/2607.28467}, 
}
  \bigskip

\end{document}